\documentclass[11pt,letterpaper]{article}
\usepackage[T1]{fontenc}
\usepackage{lmodern}
\usepackage{amsmath,amssymb,amsthm,mathtools}
\usepackage[margin=1.05in]{geometry}
\usepackage{microtype,xcolor,fancyhdr}
\definecolor{paperlink}{RGB}{0,0,0}
\usepackage{hyperref}
\hypersetup{colorlinks=true,linkcolor=paperlink,citecolor=paperlink,urlcolor=paperlink,pdfstartview=Fit,
pdftitle={Nonuniqueness of Leray-Hopf weak solutions to the three-dimensional viscous primitive equations},
pdfsubject={Mathematical fluid mechanics},pdfauthor={Menglan Liao and Zhong Tan}}
\numberwithin{equation}{section}
\newtheorem{theorem}{Theorem}[section]
\newtheorem{proposition}[theorem]{Proposition}
\newtheorem{lemma}[theorem]{Lemma}
\theoremstyle{definition}
\newtheorem{definition}[theorem]{Definition}
\newcommand{\T}{\mathbb T}
\newcommand{\R}{\mathbb R}
\newcommand{\Z}{\mathbb Z}
\newcommand{\dv}{\operatorname{div}_{H}}
\newcommand{\ddv}{\operatorname{div}_{H}\operatorname{div}_{H}}
\newcommand{\PP}{\mathbb P}
\newcommand{\Jo}{J^\circ}
\newcommand{\HN}{\mathcal H_N}
\newcommand{\HD}{\mathcal H_D}
\newcommand{\cD}{\mathcal D}
\newcommand{\cL}{\mathcal L}
\newcommand{\cK}{\mathcal K}
\newcommand{\cA}{\mathcal A}
\newcommand{\cS}{\mathcal S}
\newcommand{\cT}{\mathcal T}
\newcommand{\VV}{\mathfrak V}
\newcommand{\WW}{\mathfrak W}
\newcommand{\bB}{\mathcal B}
\newcommand{\bE}{\mathcal E}
\newcommand{\bX}{\mathcal X}
\newcommand{\eps}{\varepsilon}
\newcommand{\ii}{\mathrm i}
\newcommand{\av}[1]{\overline{#1}}
\newcommand{\norm}[1]{\lVert #1\rVert}
\newcommand{\supp}{\operatorname{supp}}
\newcommand{\lin}{\mathrm{lin}}
\newcommand{\toplayer}{h_{\mathrm{top}}}
\newcommand{\wt}{\vartheta}
\newcommand{\ee}{\mathrm e}
\newcommand{\firstauthor}{Menglan Liao}
\newcommand{\secondauthor}{Zhong Tan}
\renewenvironment{abstract}
 {\par\small\noindent\textbf{Abstract.}\enspace\ignorespaces}
 {\par}
\begin{document}
\thispagestyle{plain}
{\centering
 {\LARGE\bfseries Nonuniqueness of Leray--Hopf weak solutions to the three-dimensional viscous primitive equations\par}
 \vspace{9pt}
 {\large \firstauthor\qquad \secondauthor\par}
}
\vspace{13pt}

\begin{abstract}
We prove nonuniqueness of Leray--Hopf weak solutions to the unforced, nonrotating, isothermal primitive equations with full viscosity in dimension 3. We consider a horizontally periodic channel with impermeable, stress-free walls. We construct a continuum of global solutions with a common initial horizontal velocity. The integrals of the square and the cube of its magnitude can both be made arbitrarily small. Each solution converges strongly to this initial value in both corresponding norms, satisfies the energy equality from time zero and is smooth at positive times. For each pair of distinct solutions in this family, the difference of their horizontal velocities tends to zero in the square-integral norm as time decreases to zero. Both its horizontal gradient and its full gradient diverge in that norm. We obtain two-sided power bounds for all three distances at every sufficiently small positive time. The construction uses horizontal shears in layers accumulating at one wall. Alternating the shear directions produces a growing mode of the transfer between successive layers. We sum the iterates of the integral operator in a space with faster decay to correct this mode.
\end{abstract}

\smallskip
{\small
\par
}
\section{Introduction}\label{sec:intro}

Consider the system of three-dimensional viscous primitive equations
\begin{equation}\label{eq:pe}
 \begin{cases}
 \partial_t v+(v\cdot\nabla_H)v+W\partial_z v-\Delta v+\nabla_H p=0\,,\\
 \partial_z p=0\,,\\
 \dv v+\partial_z W=0\,.
 \end{cases}
\end{equation}
Here~$v=(v^{(1)},v^{(2)})$ and~$W$ are the horizontal and vertical velocities, respectively, and~$p$ is the pressure. We consider the unforced, nonrotating, isothermal case. We take~$x_H=(x_1,x_2)\in\T^2$, where~$\T=\R/(2\pi\Z)$, and~$0<z<\pi$,~$t>0$. Write~$x=(x_H,z)$ and~$\partial_j=\partial_{x_j}$ for~$j=1,2$. Set
\begin{equation*}
 \nabla_H=(\partial_1,\partial_2)\,,\qquad \dv v=\partial_1v^{(1)}+\partial_2v^{(2)}\,,\qquad \Delta_H=\partial_1^2+\partial_2^2\,.
\end{equation*}
Then~$\nabla=(\nabla_H,\partial_z)$ and~$\Delta=\Delta_H+\partial_z^2$. Both viscosities are equal to~$1$. Given an initial horizontal velocity~$v_0$, we impose the conditions
\begin{equation}\label{eq:bc}
 \begin{cases}
 W=0\,,\quad \partial_z v=0 & \text{at }z=0,\pi\,,\\
 v=v_0 & \text{at }t=0\,.
 \end{cases}
\end{equation}
The column constraint and the formula for the vertical velocity are
\begin{equation}\label{eq:constraint}
 \dv\int_0^\pi v\,dz=0\,,\qquad W[v](x_H,z,t)=-\int_0^z\dv v(x_H,y,t)\,dy\,.
\end{equation}
We extend~$v$ evenly and~$W$ oddly in~$z$ to~$\Omega=\T^2\times(-\pi,\pi)$, with period~$2\pi$. The constraint in~\eqref{eq:constraint} makes the integral from~$-\pi$ equal to the integral from~$0$.

Lions, Temam, and Wang~\cite{LTW} established global existence of weak solutions for a system of oceanic primitive equations. A central difficulty in proving uniqueness was already apparent in two dimensions. In a model with bottom friction, Bresch, Guill\'en-Gonz\'alez, Masmoudi, and Rodr\'iguez-Bellido~\cite{BGMR} used additional control of the vertical derivative of the horizontal velocity to obtain uniqueness. In three dimensions, Kobelkov~\cite{Kob} obtained global solvability for a large-scale ocean model. Cao and Titi~\cite{CT} established global well-posedness for strong solutions of the viscous primitive equations. Kukavica and Ziane~\cite{KZ} proved global existence of strong solutions with a Dirichlet boundary condition. Li and Titi~\cite{LT} and Furukawa et al.~\cite{FG} explicitly identified the uniqueness of general weak solutions as an open problem.

Several uniqueness results require vertical regularity. Guill\'en-Gonz\'alez and Rodr\'iguez-Bellido~\cite{GR} proved uniqueness if the vertical derivative of one solution is bounded in time in~$L^2$ and square integrable in time in~$H^1$. They treated Dirichlet and Robin bottom conditions, assuming depth bounded away from zero in the Robin case. For three-dimensional ocean models, Tachim Medjo~\cite{TM} proved uniqueness in a vertically regular class for~$L^6$ data with vertical derivative in~$L^2$. Ju~\cite{Ju} proved uniqueness in such a class for~$L^2$ data with vertical derivative in~$L^2$.

A different approach used a decomposition of the initial value. Kukavica, Pei, Rusin, and Ziane~\cite{KPRZ} treated continuous initial data by splitting off a small bounded part. In the periodic setting Li and Titi~\cite{LT} allowed a sufficiently small bounded perturbation of compatible~$L^6$ data with vertical derivative in~$L^2$. They also showed that every energy weak solution in their class is smooth at positive times and satisfies the energy equality.

Giga, Gries, Hieber, Hussein, and Kashiwabara~\cite{GGHHK} considered initial data in~$L^\infty_H L^1_z$, where the vertical integral of the absolute value is essentially bounded in the horizontal variables. They proved local uniqueness in a specified mild solution class for a sum of a bounded uniformly continuous horizontal profile with values in vertical~$L^1$ and a sufficiently small remainder in the mixed norm. With horizontal periodicity they obtained global continuation. Binz and Iida~\cite{BI} gave a weak--strong uniqueness criterion requiring two anisotropic Besov bounds on one solution.

Boutros, Markfelder, and Titi~\cite{BMT} proved nonuniqueness for generalised weak solutions of the viscous primitive equations by convex integration. Their solutions lack square integrable velocity gradients in space and time. For the two-dimensional viscous system with one horizontal coordinate, Li, Liu, Titi, and Wang~\cite{LLTW} proved uniqueness of Leray--Hopf weak solutions for arbitrary compatible square integrable initial data in a periodic channel with impermeable, stress-free walls. We study the same question with two horizontal coordinates. A horizontal shear can then oscillate perpendicular to its velocity. We use this fact in the double divergence in the vertical velocity equation.

Let~$\mathbb H$ denote the subspace of~$L^2(\Omega;\R^2)$ of fields even in~$z$ that satisfy the first condition in~\eqref{eq:constraint} in distributions. In this section~$\norm f_p$ denotes the~$L^p(\Omega)$ norm, using the Euclidean norm on vectors and the Frobenius norm on matrices. The colon in the weak formulation denotes the Frobenius inner product. We write~$C_w$ for continuity with respect to the weak topology. The subscript~$\mathrm{per}$ refers to periodic spatial functions on~$\Omega$, with values in~$\R^2$ for the velocity and the test fields. In particular,~$C_{\mathrm{per}}=C^0_{\mathrm{per}}$ and~$H^1_{\mathrm{per}}$ requires all first weak derivatives in~$L^2$. The space~$\mathcal D'(0,\infty)$ is the space of time distributions. We use the weak formulation of Li and Titi~\cite{LT} with zero Coriolis parameter.

\begin{definition}\label{def:weak}
For~$v_0\in\mathbb H$, a Leray--Hopf weak solution of~\eqref{eq:pe} and~\eqref{eq:bc} is a horizontal velocity
\begin{equation*}
 v\in C_w([0,\infty);\mathbb H)\cap L^2_{\rm loc}([0,\infty);H^1_{\rm per}(\Omega)\cap\mathbb H) \quad\text{with }v(0)=v_0
\end{equation*}
such that, for every~$\Phi\in C([0,\infty);C^1_{\rm per}\cap\mathbb H)\cap C^1([0,\infty);C_{\rm per})$ of compact support in time,
\begin{equation}\label{eq:weak}
 \int_0^\infty\!\!\int_\Omega \big\{-v\cdot\partial_t\Phi+[(v\cdot\nabla_H)v+W[v]\partial_z v]\cdot\Phi +\nabla v:\nabla\Phi\big\} \,dx\,dt=\int_\Omega v_0\cdot\Phi(0)\,dx\,.
\end{equation}
In addition, the two energy inequalities
\begin{align*}
 \frac12\frac{d}{dt}\norm{v(t)}_2^2+\norm{\nabla v(t)}_2^2&\le0
       &&\text{in }\mathcal D'(0,\infty)\,,\\
 \frac12\norm{v(t)}_2^2+\int_0^t\norm{\nabla v(s)}_2^2\,ds
   &\le\frac12\norm{v_0}_2^2 &&\text{for a.e. }t>0
\end{align*}
hold. Here and below the spatial norms use Lebesgue measure.
\end{definition}

We write~$a\lesssim b$ if~$a\le Cb$ for a constant~$C>0$. The column constraint and parity define a closed linear subspace of~$L^2$. Thus a weakly continuous field that belongs to~$\mathbb H$ almost everywhere in time belongs to it at every time. Weak continuity also gives boundedness in~$L^2$ on compact time intervals. The two convection terms are locally integrable up to time zero since~$\norm{W[v]}_2\lesssim\norm{\nabla_H v}_2$. Testing~\eqref{eq:weak} with a smooth admissible spatial field times a smooth nonincreasing cutoff equal to one at zero and supported in~$[0,\delta)$, then letting~$\delta\downarrow0$, recovers~$v(0)=v_0$ by weak continuity and density in~$\mathbb H$.

One obtains the same definition by restricting to smooth admissible tests. Indeed, extend a test locally to~$t<0$ by~$2\Phi(0)-\Phi(-t)$ and mollify in time and periodically in space with a kernel even in~$z$. The constraint and parity persist and the functions and their first derivatives converge uniformly.

Does the initial value determine the solution in Definition~\ref{def:weak}? If two solutions can have the same initial value, how fast can their horizontal velocities separate? We construct a family with a common initial value for which the horizontal velocities approach one another in~$L^2$ as~$t\downarrow0$, while the~$L^2$ distances between their gradients diverge. We write~$a\asymp b$ for two nonnegative quantities bounded above and below by constant multiples of one another.

\begin{theorem}\label{th:main}
There exists~$\sigma\in(0,1/100)$ with the following property. For every~$\eps>0$ there exists~$v_0\in\mathbb H\cap L^3(\Omega)$ with~$\norm{v_0}_2+\norm{v_0}_3<\eps$ such that, for any fixed~$B>0$, there are Leray--Hopf weak solutions~$v^\rho$,~$-B\le\rho\le B$, with this initial value. Each solution is smooth for~$t>0$ and satisfies
\begin{align}
 &v^\rho\in C([0,\infty);L^3(\Omega))\,,\qquad
 v^\rho,W[v^\rho]\in L^2(0,T;L^\infty(\Omega))\quad(0<T<\infty)\,,\label{eq:regular}\\
 &\frac12\norm{v^\rho(t)}_2^2+\int_s^t\norm{\nabla v^\rho(\tau)}_2^2\,d\tau
 =\frac12\norm{v^\rho(s)}_2^2\qquad(0\le s\le t<\infty)\,.\label{eq:energy}
\end{align}
There exists~$T_*>0$ such that, for all distinct~$\rho,\rho'\in[-B,B]$ and all~$0<t\le T_*$,
\begin{equation}\label{eq:separation}
 \begin{aligned}
 \norm{v^\rho(t)-v^{\rho'}(t)}_2
   &\asymp |\rho-\rho'|\,t^{1/4+\sigma/2}\,,\\
 \norm{\nabla_H(v^\rho-v^{\rho'})(t)}_2
   &\asymp\norm{\nabla(v^\rho-v^{\rho'})(t)}_2
    \asymp|\rho-\rho'|\,t^{-1/4+\sigma/2}\,.
 \end{aligned}
\end{equation}
The constants in~\eqref{eq:separation} and~$T_*$ may depend on~$v_0$ and~$B$, but are independent of~$\rho,\rho'$ and~$t$.
\end{theorem}

The initial value is fixed before the parameter interval is chosen. As we show in Appendix~\ref{sec:criteria}, its vertical derivative does not belong to~$L^2(\Omega)$.

The key term in the energy estimate for the difference of two solutions is the transport of a horizontal shear by the difference of the vertical velocities. Recovering that difference by~\eqref{eq:constraint} costs one horizontal derivative. We choose shears for which the corresponding term supplies the leading contribution to the energy of the difference. In Sect.~\ref{sub:work}, we compute its time integral in~\eqref{eq:work}.

Two recent preprints on the unforced three-dimensional Navier--Stokes equations provide related examples of separation from a common initial value. Hou, Qin, Song, and Zhang~\cite{HQSZ} proposed a viscous cascade construction, which motivated our use of separated scales. Buckmaster, Coiculescu, and Li~\cite{BCL} obtained two-sided power bounds on the~$L^2$ distance between members of a family of solutions. Both works concerned the whole space. We derive the transfer and separation estimates for~\eqref{eq:pe} directly.

Here the coupling between scales comes from the vertical primitive in~\eqref{eq:constraint}. We place pairs of waves in disjoint layers accumulating at the lower wall. Within a layer the waves have the same absolute vertical frequency and different central horizontal wave vectors. Vertical transport changes the phase of each wave. In products with opposite vertical signs the rapid phases cancel. Horizontal diffusion distinguishes the two responses, leaving a contribution to the column integral that reaches the next layer. We interchange the two horizontal directions at each step.

After rescaling and setting the frequency spread to zero, we find an eigenvalue~$\lambda>1$ of the one-layer transfer in Lemma~\ref{lem:eigen}. If~$\kappa$ is the ratio of successive scales, then~$\kappa^\sigma\lambda=1$ selects a solution of the homogeneous integral equation with zero initial trace. The coefficient of this solution is the parameter~$\rho$. The mode in~\eqref{eq:mode} lies outside the space with faster decay on which the powers of the integral operator are summable by~\eqref{eq:powers}. The two terms in~\eqref{eq:defect} measure the errors in the equation due to the frequency spread and the upper wall. Both lie in the faster space, where we also control the nonlinear correction. Finally, the lower bound in~\eqref{eq:ball} on a fixed ball of rescaled horizontal frequencies gives~\eqref{eq:separation}.

The paper is organized as follows. In Sect.~\ref{sec:layers}, we derive the velocity equations, choose the initial data and compute the interaction within one layer. In Sect.~\ref{sec:transfer}, we construct the inverse and then the homogeneous solution. In Sect.~\ref{sec:solutions}, we estimate the heat integrals, solve the nonlinear equations and prove Theorem~\ref{th:main}. In Appendix~\ref{sec:criteria}, we compare the data and the solutions with the hypotheses in~\cite{BI,GGHHK,LT}.

\noindent{\textbf{Notation}}. Positive constants~$c,C$ may change from line to line. Once the scale ratio and the uppermost layer are fixed, constants may depend on them unless uniformity is specified. We indicate dependence on the parameter bound~$B$ by a subscript when needed. Norms without a spatial domain refer to the column under consideration. A bar on a physical field denotes its vertical average. On a complex number or a Fourier coefficient evaluated at a point it denotes componentwise complex conjugation.

\section{The velocity equations and the layers}\label{sec:layers}

We write the integral equations for both velocities. In the equation for~$W$ the column integral of the horizontal stress carries two horizontal derivatives. Only one occurs in the momentum equation. The relation between the two equations will allow us to estimate the velocities in different spaces.

\subsection{The two fluxes}

Until we return to the full periodic cell, spatial norms are taken on~$\Omega_+=\T^2\times(0,\pi)$. We use~$J$ and the vertical average componentwise on integrable functions of~$z$, and~$Q$ on continuous profiles. With the other variables suppressed, put
\begin{equation*}
 Jf(z)=\int_0^z f(y)\,dy\,,\quad \bar f=\frac1\pi Jf(\pi)\,,\quad Qf(z)=f(z)-\frac z\pi f(\pi)\,,\quad \Jo=QJ\,.
\end{equation*}
Write~$G=\nabla_H\Delta_H^{-1}\dv$, with value zero on the horizontal zero mode, and~$\PP f=f-G\bar f$. For horizontal vectors~$a,b$ and a tensor~$T$ we set~$(a\otimes b)_{ij}=a^{(i)}b^{(j)}$ and~$(\dv T)^{(i)}=\sum_{j=1}^2\partial_j T_{ij}$. For~smooth fields, incompressibility gives
\begin{equation*}
 (v\cdot\nabla_H)v+W\partial_z v=\dv(v\otimes v)+\partial_z(Wv)\,.
\end{equation*}
When we take the horizontal divergence of the vertical average of the momentum equation in~\eqref{eq:pe}, the time derivative and the horizontal Laplacian vanish by~\eqref{eq:constraint}. Both~$Wv$ and~$\partial_zv$ vanish at the walls by~\eqref{eq:bc}. Thus
\begin{equation*}
 \Delta_H p=-\ddv\av{v\otimes v}\,,\qquad \nabla_H p=-G\dv\av{v\otimes v}\,.
\end{equation*}
With~$D=\partial_t-\Delta$ the equations take the form
\begin{equation}\label{eq:flux}
 \begin{cases}
 Dv=-\PP\dv(v\otimes v)-\partial_z(Wv)\,,\\
 DW=\Jo\ddv(v\otimes v)+\dv(Wv)\,.
 \end{cases}
\end{equation}
Indeed,~$J\partial_z^2v=\partial_z v-\partial_zv|_{z=0}=\partial_z^2Jv$. Applying~$-\dv J$ to the first equation therefore gives the second, since~$J\dv\PP f=\Jo\dv f$ and~$J\partial_z(Wv)=Wv$.

Let~$N_s,D_s$ be the vertical Neumann and Dirichlet heat semigroups, respectively. Put
\begin{equation*}
 S_N(s)=\ee^{s\Delta_H}N_s\,,\qquad S_D(s)=\ee^{s\Delta_H}D_s\,,\qquad \HN f(t)=\int_0^t S_N(t-\tau)f(\tau)\,d\tau\,.
\end{equation*}
Define~$\HD$ with~$S_D$ in place of~$S_N$. For a horizontal tensor~$T$ and vector~$C$ for which the following heat integrals converge absolutely in~$L^2(0,\pi)$ at each horizontal mode, put
\begin{equation}\label{eq:operators}
 \begin{aligned}
 \VV(T,C)&=-\HN\PP\dv T-\partial_z\HD C\,,\\
 \WW(T,C)&=\HD\Jo\ddv T+\HD\dv C\,.
 \end{aligned}
\end{equation}
These outputs satisfy
\begin{equation}\label{eq:automatic}
 \dv\av{\VV(T,C)}=0\,,\qquad -\dv J\VV(T,C)=\WW(T,C)\,.
\end{equation}
Indeed,~$\Jo N_s=D_s\Jo$ since~$\Jo$ takes~$1$ to~$0$ and~$\cos(nz)$ to~$\sin(nz)/n$ for~$n\ge1$. At positive heat times we also have
\begin{equation*}
 \dv\PP f=\dv(f-\bar f)\,,\qquad J\partial_z D_s C=D_s C\,,\qquad \av{\partial_z D_s C}=0\,.
\end{equation*}
We take the derivative in~\eqref{eq:operators} inside the heat integral. In Sect.~\ref{sub:fixed} we verify absolute convergence in~$L^2(0,\pi)$, where~$J$ is bounded. Thus~\eqref{eq:automatic} holds without a compatibility assumption on the input fluxes.

\subsection{A sequence of horizontal shears}

The construction uses two waves of the same absolute vertical frequency and their conjugates. Their central horizontal wave vectors are zero and a vector of length~$1/h$ perpendicular to the velocity, where~$h$ is the scale of the layer. We interchange the horizontal axes from one layer to the next. The use of separated scales in this construction was motivated by the viscous cascade of Hou, Qin, Song, and Zhang~\cite{HQSZ}.

Fix~$\kappa>0$ small with~$\kappa^{-1}\in\mathbb N$, and put~$K=8/\kappa^2$. Choose an integer~$j_0\ge1$. We sum over~$h=h_j=\kappa^j$ for integers~$j\ge j_0$ and write~$\toplayer=\kappa^{j_0}$. Set
\begin{equation}\label{eq:scales}
 \gamma=\frac13\,,\qquad \beta_1=\frac16\,,\qquad \beta_2=\frac1{12}\,,\qquad \delta_h=h^\gamma\,,\qquad I_h=[\delta_h,2\delta_h]\,.
\end{equation}
Take~$2\kappa^\gamma<1$ and~$3\delta_{\toplayer}<\pi$. The intervals~$I_h$ are disjoint and accumulate at the bottom. Fix a real~$a\in C_c^\infty(1,2)$ with~$\int a^2=1$ and set~$a_h(z)=\delta_h^{-1/2}a(z/\delta_h)$. Let~$S$ interchange the two coordinates,~$S_j=S^j$ and~$e_h=S_j e_1$, where~$e_1,e_2$ are the coordinate vectors. For~$k\in\Z^2$ we use the horizontal Fourier convention
\begin{equation*}
 f_k(z)=\frac{1}{(2\pi)^2}\int_{\T^2} f(x_H,z)\ee^{-\ii k\cdot x_H}\,dx_H\,,\qquad f=\sum_{k\in\Z^2} f_k(z)\ee^{\ii k\cdot x_H}\,,\qquad \ii^2=-1\,.
\end{equation*}
In the layer of scale~$h$ we use local time and frequency
\begin{equation}\label{eq:locals}
 s=t/h^2\,,\qquad q=hS_jk\in h\Z^2\,.
\end{equation}

Let~$\mu_h$ be the uniform probability on~$\{\xi\in h\Z^2:|\xi_i|\le h^{\beta_i},\ i=1,2\}$. For~$\epsilon=\pm1$,~$m=0,1$ and~$\xi\in\supp\mu_h$ write
\begin{equation*}
 p=\epsilon m e_2+\xi\,,\qquad c_{\epsilon,0}=1\,,\qquad c_{\epsilon,1}=-\ii\epsilon\,.
\end{equation*}
Here~$p$ is a local wave vector, and~$\mu_h(\xi)$ denotes the mass of the atom~$\xi$. Sums over~$\epsilon,m,\xi$ use the ranges just specified. Define
\begin{equation}\label{eq:layer}
 A_h(t,x_H,z)=\sqrt{\frac Kh}\,a_h(z)e_h \sum_{\epsilon,m,\xi} c_{\epsilon,m}\mu_h(\xi) \exp\left(\frac{\ii\epsilon\kappa z+\ii S_jp\cdot x_H}{h} -(\kappa^2+|p|^2)\frac{t}{h^2}\right)\,.
\end{equation}
Both~$\kappa/h$ and~$1/h$ are integers. The terms with~$(\epsilon,\xi)$ and~$(-\epsilon,-\xi)$ are conjugate. The heat factor retains the full wave vector of each summand. Set
\begin{equation}\label{eq:background}
 A=\sum_h A_h\,,\quad M=G\bar A\,,\quad U=A-M\,,\quad L=-\dv\Jo A=-\dv JU\,,\quad v_0=U(0)\,.
\end{equation}
For every mode of~$A_h$ we have~$|k\cdot e_h|=|\xi_1|/h\le h^{-1+\beta_1}$. Differentiating along~$e_h$ thus saves a factor~$h^{\beta_1}$ relative to the scale~$h^{-1}$. The width of the rectangle in the other direction will help make the initial norm small.

\begin{lemma}\label{lem:data}
The field~$U$ is smooth at positive times, has finite dissipation on every finite interval and is continuous into~$L^2\cap L^3$ up to time zero. Its initial value, extended evenly, belongs to~$\mathbb H$ and tends to zero in both norms as~$\toplayer\downarrow0$ for fixed~$\kappa$.
\end{lemma}

\begin{proof}
Counting the lattice points in the rectangle with widths specified by~\eqref{eq:scales}, we bound the largest atom of~$\mu_h$ by~$C h^{d_0}$, where~$d_0=2-\beta_1-\beta_2=7/4$. For each fixed~$(\epsilon,m)$ the horizontal modes in~\eqref{eq:layer} are distinct. Parseval's identity and~$\sum_\xi\mu_h(\xi)^2\le\max_\xi\mu_h(\xi)$ give
\begin{equation}\label{eq:data}
 \norm{A_h(t)}_2+h\norm{\nabla A_h(t)}_2 \lesssim h^{(d_0-1)/2}\ee^{-\kappa^2t/h^2} =h^{3/8}\ee^{-\kappa^2t/h^2}\,.
\end{equation}
The projection~$\PP$ is contractive in these two norms, since it removes an orthogonal component of the vertical mean and leaves vertical derivatives unchanged. Integration in time gives~$\norm{\nabla\PP A_h}_{L^2((0,\infty)\times\Omega_+)}\lesssim h^{3/8}$. The multiplier of~$G$ has norm at most one. Summing the absolute Fourier coefficients and then using~\eqref{eq:data}, we get
\begin{equation*}
 \norm{\PP A_h}_\infty\lesssim h^{-2/3}\,,\qquad \norm{\PP A_h}_3^3\le\norm{\PP A_h}_\infty\norm{\PP A_h}_2^2\lesssim h^{3/4-2/3}=h^{1/12}\,.
\end{equation*}
These bounds are summable after taking the appropriate roots. At positive times the exponential in~\eqref{eq:data} absorbs any fixed power of~$h^{-1}$, giving local uniform convergence of all differentiated series. The column constraint follows from~$\dv\av{\PP A_h}=0$.
\end{proof}

\subsection{The interaction of two waves}

Write~$v=U+u$ and~$W=L+w$. We shall solve the two integral equations
\begin{equation}\label{eq:mild}
 \begin{cases}
 u=\VV(v\otimes v,Wv)-\HN DU\,,\\
 w=\WW(v\otimes v,Wv)-\HD DL\,.
 \end{cases}
\end{equation}
Each~$A_h$ is supported away from the walls, and~$M$ is independent of~$z$. Thus~$U_z$ vanishes at the walls for~$t>0$ and~$DL=-\dv J DU$. Since~$\dv\av{DU}=0$, the commutation formula for~$\Jo$ gives~$-\dv J\HN DU=\HD DL$. By~\eqref{eq:automatic}, any solution of~\eqref{eq:mild} satisfies
\begin{equation}\label{eq:reconstruction}
 \dv\bar u=0\,,\qquad w=-\dv Ju\,.
\end{equation}
Thus we may estimate the right sides of~\eqref{eq:mild} before imposing any relation between the two inputs.

We retain the following two linear terms in the first and second equations, respectively,
\begin{equation}\label{eq:DL}
 \cD_c w=-\partial_z\HD(wA)\,,\qquad \cL u=\HD\Jo\ddv(A\otimes u+u\otimes A)\,.
\end{equation}
The leading contribution of the derivative in~$\cD_c$ comes from the rapid vertical phase of~$A$. When the resulting wave meets a second wave with opposite vertical frequency in~$\cL$, the column integral sees their product without rapid oscillation. We now compute this part of~$\cL\cD_c$ and estimate the error in Sect.~\ref{sec:solutions}.

We use~$x,y$ for rescaled times and write~$E_q(x)=\exp(-|q|^2x)$. For~$\epsilon,m,\xi$ as in~\eqref{eq:layer}, set~$b_{\epsilon,m,\xi}(x)=c_{\epsilon,m}\mu_h(\xi)\exp(-(\kappa^2+|p|^2)x)$. Define~$\cD_0$ by keeping the vertical heat multiplier and derivative of the carrier wave alone. Its contribution from layer~$h$ to mode~$k$ at time~$h^2s$ is
\begin{align}
 (\cD_{0,h}w)_k(h^2s,z)
 &=-\ii\kappa\sqrt{Kh}\,a_h(z)e_h
   \sum_{\epsilon,m,\xi}\epsilon\,\ee^{\ii\epsilon\kappa z/h}\notag\\
 &\quad{}\cdot\int_0^s E_q(s-x)\ee^{-\kappa^2(s-x)}
       b_{\epsilon,m,\xi}(x)\,w_{k-S_jp/h}(h^2x,z)\,dx\,.\label{eq:D0}
\end{align}
Here~$\cD_0=\sum_h\cD_{0,h}$. Denote by~$\cL_0$ the operator in~\eqref{eq:DL} obtained from~$\cL$ by replacing~$S_D(s)$ in its time integral by~$\ee^{s\Delta_H}$. The supports of~$\cD_{0,h}w$ and~$A_{h'}$ are disjoint if~$h'\ne h$. We first compute one layer. The absolute summability bounds following~\eqref{eq:two} in the proof of Lemma~\ref{lem:heat} justify summation over the layers.

Write~$G_h(s,q,z)=w_{S_jq/h}(h^2s,z)$. Use indices~$i=1,2$ for the outer and inner waves, respectively. Let~$\xi^{(1)},\xi^{(2)}$ be independent random vectors with law~$\mu_h$ and let~$\mathbb E$ denote expectation in these vectors. For~$\epsilon_i\in\{-1,1\}$ and~$m_i\in\{0,1\}$ put
\begin{equation*}
 p^{(i)}=\epsilon_i m_i e_2+\xi^{(i)}\,,\qquad c_i=c_{\epsilon_i,m_i}\,.
\end{equation*}
Let~$T_h=A_h\otimes\cD_{0,h}w+\cD_{0,h}w\otimes A_h$. The Fourier mode of~$\cD_{0,h}w$ paired with the outer wave is~$k-S_jp^{(1)}/h$. For the three heat factors write
\begin{equation*}
 d_{12}(x,y)=\ee^{-|p^{(1)}|^2y-|p^{(2)}|^2x-2\kappa^2y}\qquad(0<x<y)\,.
\end{equation*}
By~\eqref{eq:layer} and~\eqref{eq:D0}, the coefficient~$h^2(\ddv T_h)_k(h^2 y,z)$ is the sum over~$\epsilon_i,m_i$ of the expectations of
\begin{align*}
 &2\ii\epsilon_2 K\kappa q_1^2 a_h(z)^2
 \ee^{\ii(\epsilon_1+\epsilon_2)\kappa z/h}c_1c_2\\
 &\quad{}\cdot\int_0^y E_{q-p^{(1)}}(y-x)
 d_{12}(x,y)\,G_h(x,q-p^{(1)}-p^{(2)},z)\,dx\,.
\end{align*}
The prefactor follows from
\begin{equation*}
 h^2(-2(k\cdot e_h)^2)\sqrt{K/h}\,(-\ii\epsilon_2\kappa\sqrt{Kh}) =2\ii\epsilon_2 K\kappa q_1^2\,.
\end{equation*}
The three vertical heat factors in~$d_{12}$ have time lengths~$x,y-x,y$, whose sum is~$2y$. To obtain~$\cL_0\cD_0w$, multiply by~$E_q(s-y)$, integrate in~$0<y<s$ and apply~$\Jo$ in~$z$.

For opposite vertical signs set~$\epsilon_2=\epsilon$,~$\epsilon_1=-\epsilon$. The oscillatory factor is then one. On a local history~$f:[0,\infty)\times h\Z^2\to\mathbb C$ for which the integral exists, we obtain
\begin{equation}\label{eq:kernel}
 \begin{aligned}
 (\cA_h f)(s,q)
 &=\sum_{\epsilon,m_1,m_2} 2\ii\epsilon K\kappa q_1^2 c_1 c_2\\
 &\quad{}\cdot\mathbb E\int_{0<x<y<s} E_q(s-y)E_{q-p^{(1)}}(y-x)d_{12}(x,y)\,f(x,q-p^{(1)}-p^{(2)})\,dx\,dy\,.
 \end{aligned}
\end{equation}
The pair~$(m_1,m_2)=(0,0)$ cancels on summing over~$\epsilon$. For~$(0,1),(1,0),(1,1)$ the factors~$\ii\epsilon c_1 c_2$ are~$1,-1,\ii\epsilon$, respectively.

With~$\Jo=QJ$, the contribution of the opposite signs is~$Q\cK w$, where
\begin{equation}\label{eq:K}
 (\cK w)_k(t,z)=\sum_{h=h_j}\int_0^z a_h(y)^2 \big(\cA_h G_h(\cdot,\cdot,y)\big)(t/h^2,hS_j k)\,dy\,.
\end{equation}
Thus~$\cL_0\cD_0=Q\cK+\mathcal R_{\rm same}$, where~$\mathcal R_{\rm same}$ denotes the contributions with~$\epsilon_1=\epsilon_2$. The operator~$Q$ supplies the correction at the upper wall. In the equation~$w=\cK w$, the layers below~$I_h$ contribute a value constant in~$z$ on~$I_h$. Write~$f=G_h(\cdot,\cdot,\delta_h)$ for this incoming history. Inside the layer the history is~$\exp(\theta_h(z)\cA_h)f$, where
\begin{equation*}
 \theta_h(z)=\int_0^z a_h(y)^2\,dy\,.
\end{equation*}
For a bounded operator~$P_0$ we use~$\exp(P_0)=\sum_{n\ge0}P_0^n/n!$, with~$P_0^0=I$ the identity. This exponential solves~$\partial_z G_h=a_h^2\cA_h G_h$ with~$G_h(\cdot,\cdot,\delta_h)=f$, also where~$a_h$ vanishes. We justify the operator exponential below. The incoming history in units of~$h$ is~$f/h$. At the upper endpoint~$\theta_h=1$, so the outgoing history in the same units is~$\exp(\cA_h)(f/h)$. For the next layer, of scale~$h/\kappa$, the normalization changes by the factor~$h/(h/\kappa)=\kappa$. The corresponding map on normalized histories is
\begin{equation}\label{eq:R}
 (Rf)(s,q)=\kappa f(s/\kappa^2,\kappa S q)\,.
\end{equation}
Indeed, a fixed physical time and Fourier mode with coordinates~$(s,q)$ in the next layer have coordinates~$(s/\kappa^2,\kappa S q)$ in the current one. Thus the next normalized input is~$R\exp(\cA_h)(f/h)$.

\section{Transfer between the layers}\label{sec:transfer}

We first suppress the horizontal spread of the waves and find an eigenfunction of the transfer operator. Its eigenvalue determines a decay rate at which the homogeneous integral equation has a nonzero solution. At a slightly faster rate we sum all powers of the integral operator with the full horizontal spread. The difference between these rates leaves room to correct the eigenfunction and to solve the nonlinear equations.

\subsection{Local histories}

To compare transfers across successive layers we first estimate the operator acting within a single layer. Let~$\cA$ denote~\eqref{eq:kernel} with~$\xi^{(1)}=\xi^{(2)}=0$, acting on continuous frequencies~$q\in\R^2$. We write~$\cA_h^+,\cA^+$ for the corresponding positive operators obtained by first cancelling the pair~$(0,0)$ and then taking absolute values of the remaining coefficients. Put
\begin{equation*}
 P=8\,,\qquad m_s(q)=(1+\sqrt s\,|q|)^P\,,\qquad \norm{f}_{\bB}=\sup_{s,q}m_s(q)|f(s,q)|\,,\quad \norm{f}_{\bE}=\sup_{s,q}\ee^{-|q|}|f(s,q)|\,.
\end{equation*}
The supremum is pointwise over~$s\ge0$ and over the frequency set in use, either~$\R^2$ or~$h\Z^2$. The spaces~$\bB,\bE$ consist of complex Borel functions on the indicated product with the respective norm finite. On continuous frequencies let~$\bB^1$ and~$\bX$ be the spaces with the weights of~$\bB$ and~$\bE$, respectively, and with~$|f(s,q)|$ replaced in the norm by
\begin{equation*}
 |f(s,q)|+\frac{|\nabla_q f(s,q)|}{1+\sqrt s}\,.
\end{equation*}
In these two spaces we require continuity of~$f$ and~$\nabla_q f$. All four spaces are Banach spaces. By~\eqref{eq:R},~$\norm R\le\kappa$ in each case. Indeed, the derivative weight is preserved up to the factor~$\kappa$ since~$\kappa(1+\sqrt s/\kappa)\le1+\sqrt s$. On lattices the target has spacing~$h/\kappa$, and~$m_s(q)=m_{s/\kappa^2}(\kappa S q)$.

\begin{lemma}\label{lem:local}
Let~$A'$ be any of~$\cA_h,\cA_h^+,\cA,\cA^+$. For fixed~$\kappa$, these operators are uniformly bounded on~$\bB$ and~$\bE$. Suppose~$m_x(p)|f(x,p)|\le(1+\sqrt x)^L$ for every~$(x,p)$ and some~$L\ge0$. Then
\begin{equation}\label{eq:local}
 m_s(q)|A'f(s,q)|\lesssim_{\kappa,L} \min\{s,(1+|q|)^{-2}\}\,.
\end{equation}
For~$|q|\le b$ the left side is also bounded by~$C_{\kappa,b}\min(1,s)\norm f_{\bE}$. On continuous frequencies the two operators~$\cA,\cA^+$ are bounded on~$\bB^1$ and~$\bX$. For these two operators the same bounds hold with~$|A'f(s,q)|$ replaced by
\begin{equation*}
 |A'f(s,q)|+\frac{|\nabla_q A'f(s,q)|}{1+\sqrt s}\,,
\end{equation*}
provided that in~\eqref{eq:local} we take~$L=0$ and~$\norm f_{\bB^1}\le1$, and in the bounded frequency estimate we replace~$\norm f_{\bE}$ by~$\norm f_{\bX}$.
\end{lemma}

\begin{proof}
For~$|q|\ge10$ the shifted frequencies have lengths comparable to~$|q|$. Part of the two horizontal heat factors absorbs the weight ratio, since
\begin{equation*}
 \frac{m_s(q)}{m_x(q-p^{(1)}-p^{(2)})}\le C(1+\sqrt{s-x}\,|q|)^P\,.
\end{equation*}
We absorb~$(1+\sqrt x)^L$ by~$\ee^{-2\kappa^2 y}$. The remaining bound is
\begin{equation*}
 C_{\kappa,L}|q|^2\int_0^s(s-x)\ee^{-c|q|^2(s-x)}\,dx \lesssim_{\kappa,L}\min\{|q|^2s^2,|q|^{-2}\}\,.
\end{equation*}
The geometric mean of the two bounds is~$s$. For bounded~$q$ we use~$E_q(s-y)$ and part of~$\ee^{-2\kappa^2y}$ to absorb~$m_s(q)$, leaving a bound of order~$\min(1,s^2)$. All input frequencies in this case are bounded. For the~$\bE$ bound on the whole space, a frequency shift costs a bounded factor,~$\int_0^s |q|^2E_q(s-y)\,dy\le1$, and~$y\ee^{-2\kappa^2y}$ is bounded.

Differentiating a horizontal heat kernel costs at most~$C\sqrt s$ and half its exponent. The derivative of~$q_1^2$ costs at most~$2|q|$, which is bounded at low frequencies and at most~$2|q|^2$ at high frequencies. For the derivative on the input we use~$1+\sqrt x\le1+\sqrt s$. The same integrable bounds on compact sets justify differentiation under the integral.
\end{proof}

We need convergence with respect to the wave vectors on smooth functions of frequency. Let~$i_h$ denote restriction to~$h\Z^2$. For~$(\mathcal U_h,\mathcal U)=(\cA_h,\cA)$ or~$(\cA_h^+,\cA^+)$, we have
\begin{align}
 \norm{(\mathcal U_h i_h-i_h\mathcal U)f}_{\bE}
    &\lesssim_\kappa h^{\beta_2}\norm f_{\bX}\,,\label{eq:shiftE}\\
 m_s(q)|(\mathcal U_h i_h-i_h\mathcal U)f(s,q)|
    &\lesssim_\kappa h^{\beta_2}\min(1,s)\norm f_{\bB^1}\,.\label{eq:shiftB}
\end{align}
To see this, replace~$\xi^{(i)}$ by~$u\xi^{(i)}$ for~$0\le u\le1$ in each summand of~\eqref{eq:kernel} and differentiate in~$u$ before restricting~$q$. The outer kernel and~$q_1^2$ stay fixed. A derivative costs at most~$C h^{\beta_2}(1+\sqrt y)$ and half the exponents of the differentiated Gaussians. This follows for the input from the definition of the derivative norms. The extra time factor is absorbed by~$\ee^{-\kappa^2y}$. The frequency comparisons in the proof of Lemma~\ref{lem:local} hold along the whole segment and give~\eqref{eq:shiftE} and~\eqref{eq:shiftB}. No continuity of an arbitrary lattice input under frequency shifts is needed.

\subsection{The expanding mode}

Let~$\cT=R\exp(\cA)$. The change of axes in~$R$ has a simple effect on~\eqref{eq:kernel}. After this change each successive application of~$\cA$ sees the same first frequency~$\kappa q_2$. Only one pair of horizontal waves contributes to the limit of~$\cT$ as~$\kappa\downarrow0$. We shall also use the limit for the positive operator in order to bound repeated interactions.

\begin{lemma}\label{lem:eigen}
Set
\begin{equation*}
 g(s,q)=q_2^2 E_q(s)(1-\ee^{-2s})\,,\qquad \ell(f)=\int_0^\infty \ee^{-x}\sum_{\epsilon=\pm1}f(x,\epsilon e_2)\,dx\,.
\end{equation*}
For~$\mathcal U=\cA$ or~$\cA^+$ and fixed~$b\in[1,2]$,
\begin{equation}\label{eq:rank}
 \norm{R\exp(b\mathcal U)-8b\,g\ell}_{\bX\to\bX}=O(\kappa)\,.
\end{equation}
For all sufficiently small~$\kappa$,~$\cT$ has a real eigenvalue~$\lambda=4+O(\kappa)$ with an eigenfunction~$H\in\bB^1$ satisfying~$\ell(H)=1$ and~$H(s,-q)=\av{H(s,q)}$. If~$\sigma=\log\lambda/\log(1/\kappa)$ and~$H_\theta=\exp(\theta\cA)H$, then, uniformly for~$0\le\theta\le1$,
\begin{equation}\label{eq:profile}
 m_s(q)\left(|H_\theta(s,q)|+\frac{|\nabla_q H_\theta(s,q)|}{1+\sqrt s}\right) \lesssim_\kappa\min\{1,s^{(1+\sigma)/2}\}\,.
\end{equation}
\end{lemma}

\begin{proof}
For~$n\ge1$ the time variables in~$R\mathcal U^n$ satisfy
\begin{equation*}
 0<x_n<y_n<\cdots<x_1<y_1<s/\kappa^2\,.
\end{equation*}
For each of the at most~$6^n$ choices of the wave labels left after cancellation, the prefactor has modulus~$\kappa(16\kappa q_2^2)^n$. At least one horizontal wave in each pair has length one. Thus the product of the background factors is bounded by~$\exp(-\sum_i x_i-2\kappa^2y_1)$. Integrating~$y_1$ costs at most~$(2\kappa^2)^{-1}$. Since~$\sum_{i=2}^n y_i\le\sum_{i=1}^n x_i$, the remaining ordered integral is at most~$2^{2n-1}/(2n-1)!$, by integrating the symmetric exponential of minus half the sum of the remaining variables.

If~$Q_n$ is the final input frequency, then~$|Q_n-\kappa S q|\le n$ and~$\ee^{-|q|+|Q_n|}\le\ee^n\ee^{-(1-\kappa)|q|}$. Differentiation of a horizontal heat factor with respect to~$q$ costs at most~$C\kappa\sqrt{s/\kappa^2}$ after giving up half of that factor's exponent. For the input we have~$\kappa(1+\sqrt{x_n})\le1+\sqrt s$. Including the derivative of the prefactor and taking~$\kappa\le1/2$ gives
\begin{align*}
 \norm{R\mathcal U^n}_{\bX\to\bX}
 &\le \frac{C^n(1+n)\kappa^{n-1}}{(2n-1)!}
       \sup_{u\ge0}(1+u)^{2n}\ee^{-u/2}\\
 &\le C_1^n(1+n)^2\kappa^{n-1}\,.
\end{align*}
For the last inequality use~$u=4n-1$ at the maximum and~$(2n)!\ge(2n/\ee)^{2n}$. The sum with coefficients~$b^n/n!$ over~$n\ge2$ is~$O(\kappa)$. The zeroth term is~$R$. In the term~$n=1$, the choices~$m_1=1$ contribute~$O(\kappa^2)$ since their time integral is bounded by~$\int_0^\infty y_1\ee^{-y_1}\,dy_1=1$.

For the remaining pair~$(m_1,m_2)=(0,1)$, both choices of~$\epsilon$ give positive coefficients in both operators. The two horizontal heat kernels in~\eqref{eq:kernel} now combine. Integrating~$y$ gives
\begin{equation}\label{eq:rankterm}
 8bq_2^2\sum_{\epsilon=\pm1}\int_0^{s/\kappa^2} E_q(s-\kappa^2x)(\ee^{-2\kappa^2x}-\ee^{-2s})\ee^{-x} f(x,\kappa S q-\epsilon e_2)\,dx\,.
\end{equation}
In~\eqref{eq:rankterm}, for~$\norm f_{\bX}\le1$, replacing the input frequency by~$-\epsilon e_2$ costs at most~$C\kappa(1+|q|)(1+\sqrt x)\ee^{\kappa|q|}$, including the normalized derivative. In the derivative estimate the term at the fixed frequency has zero derivative with respect to~$q$. On~$s\ge\kappa^2x$, use~$E_q(s)=E_q(s-\kappa^2x)E_q(\kappa^2x)$ to replace the first two factors of the integrand by~$E_q(s)(1-\ee^{-2s})$. With~$a=\kappa^2x\le s$, the difference is
\begin{equation*}
 E_q(s-a)\big\{\ee^{-2a}-1+(1-\ee^{-2s})(1-E_q(a))\big\}\,.
\end{equation*}
The expression in braces and its gradient are bounded by~$C a(1+|q|^2)$ and~$2a|q|$, respectively. Since~$|\nabla_q E_q(s-a)|\le C\sqrt s$, both the difference and its normalized derivative are~$O(\kappa^2x(1+|q|)^2)$. On~$s<\kappa^2x$ use~$1-\ee^{-2s}\le2\kappa^2x$ for the omitted part. Multiplication by~$\ee^{-|q|-x}$ and integration prove~\eqref{eq:rank}.

Since~$\ell(g)=2(1/2-1/4)=1/2$, the nonzero eigenvalue of~$8g\ell$ is~$4$. To construct the perturbed eigenfunction, let~$B_\kappa=\cT-8g\ell$. The operator~$\cT$ commutes with~$f(s,q)\mapsto\av{f(s,-q)}$ by reversing~$q$ and~$\epsilon$ in~\eqref{eq:kernel}. Hence
\begin{equation*}
 F(a)=8\ell\big((aI-B_\kappa)^{-1}g\big)=4/a+O(\kappa)\,,\qquad 3\le a\le5\,,
\end{equation*}
is real and continuous, with the uniform estimate following from the Neumann series. Take~$\lambda\in(3,5)$ with~$F(\lambda)=1$. Then~$\lambda=4+O(\kappa)$ and~$H=8(\lambda I-B_\kappa)^{-1}g$ has the claimed symmetry, normalization and eigenvalue.

We next pass from the exponential weight to the time-dependent polynomial weight. Take a smooth radial cutoff~$\psi_{b_*}$ equal to zero on~$|q|\le b_*$, equal to one on~$|q|\ge2b_*$, with values in~$[0,1]$ and~$|\nabla\psi_{b_*}|\le C/b_*$. Here~$b_*\ge10/\kappa$ is a frequency radius. Write
\begin{equation*}
 V=R+\psi_{b_*}(\cT-R)\,,\qquad (\lambda I-V)H=(1-\psi_{b_*})(\cT-R)H\,.
\end{equation*}
Write~$\mathfrak d_s f(q)=|f(s,q)|+|\nabla_q f(s,q)|/(1+\sqrt s)$. The chain rule gives
\begin{align*}
 \mathfrak d_s(Rf)(q)&\le\kappa \mathfrak d_{s/\kappa^2}f(\kappa S q)\,,\\
 \mathfrak d_s(\psi_{b_*}f)(q)&\le\psi_{b_*}(q)\mathfrak d_s f(q)+\frac{C\,\mathbf{1}_{\{b_*\le |q|\le2b_*\}}}{b_*(1+\sqrt s)}|f(s,q)|\,.
\end{align*}
Since~$\cT-R=R\cA\int_0^1\exp(u\cA)\,du$, the bounded frequency estimate of Lemma~\ref{lem:local} on~$|\kappa S q|\le2\kappa b_*$ puts~$(1-\psi_{b_*})(\cT-R)H$ in~$\bB^1$. On the support of~$\psi_{b_*}$ and its gradient we have~$|\kappa S q|\ge\kappa b_*$. By~\eqref{eq:local} and the identity~$m_s(q)=m_{s/\kappa^2}(\kappa S q)$,
\begin{equation*}
 \norm V_{\bB^1\to\bB^1}\le\kappa+C_\kappa(1+\kappa b_*)^{-2}\,.
\end{equation*}
In~$\bX$ the ratio of the two exponential weights is~$\ee^{-(1-\kappa)|q|}$, so~$\norm V_{\bX\to\bX}\le\kappa+C_\kappa\ee^{-(1-\kappa)b_*}$. Choose~$b_*$ so both bounds are below~$\lambda$. Applied to the right side of the equation for~$H$, the two Neumann series for~$(\lambda I-V)^{-1}$ have identical partial sums. Since~$\norm f_{\bX}\le\norm f_{\bB^1}$, their limits agree in~$\bX$. Hence~$H\in\bB^1$.

Finally, let~$M_0(s)$ be the supremum over~$q$ of the left side of~\eqref{eq:profile} at~$\theta=0$. Applying~\eqref{eq:local} to~$(\exp(\cA)-I)H$ in the eigenvalue equation yields
\begin{equation*}
 M_0(s)\le\kappa^{1+\sigma}M_0(s/\kappa^2)+C_\kappa\min(1,s)\,.
\end{equation*}
For~$0<s<1$ stop at the first~$n$ with~$s\kappa^{-2n}\ge1$. Then~$\kappa\sqrt s<\kappa^n\le\sqrt s$. Since~$0<\sigma<1$, iteration gives
\begin{align*}
 M_0(s)&\le\kappa^{n(1+\sigma)}\norm H_{\bB^1}+C_\kappa s\sum_{i=0}^{n-1}\kappa^{(\sigma-1)i}\\
 &\le C_\kappa\big(s^{(1+\sigma)/2}+s\kappa^{(\sigma-1)n}\big)\le C'_\kappa s^{(1+\sigma)/2}\,.
\end{align*}
At~$s=0$ the same recurrence gives~$M_0(0)\le\kappa^{1+\sigma}M_0(0)$, whence~$M_0(0)=0$. Finally, apply~\eqref{eq:local} to~$H_\theta-H=\cA\int_0^\theta\exp(u\cA)H\,du$. The integral is uniformly bounded in~$\bB^1$ for~$0\le\theta\le1$, which proves~\eqref{eq:profile}.
\end{proof}

\subsection{An inverse for faster decay}

Since~$\lambda\to4$ in Lemma~\ref{lem:eigen}, we can take~$\kappa$ sufficiently small, subject to the further restrictions below, and set
\begin{equation}\label{eq:exponents}
 0<\sigma<1/100\,,\qquad d=1.01\sigma\,,\qquad \alpha=\sigma/4\,,\qquad c_0=(1-\gamma)\alpha=\sigma/6\,.
\end{equation}
We return to physical time and frequency. Write~$r=\sqrt t$ and~$0<t\le T=R_0^2\le1$. For a vertical norm~$E$ define
\begin{equation*}
 [f]_E(t)=\sup_k m_t(k)\norm{f_k(t)}_E\,,\qquad |f|_E(t)=\sum_k m_t(k)\norm{f_k(t)}_E\,.
\end{equation*}
In~$[f]_p$ and~$|f|_p$,~$1\le p\le\infty$, take~$E=L^p(0,\pi)$. A single vertical profile~$g$ has norm~$\norm g_p$ on this interval and H\"older seminorm
\begin{equation*}
 [g]_\beta=\sup_{0\le z<y\le\pi}\frac{|g(y)-g(z)|}{|y-z|^\beta}\qquad(0<\beta<1)\,.
\end{equation*}
We use the same formula with circle distance for periodic profiles. We denote the seminorm alone by~$\dot C^\beta$ in the two weighted expressions above. Put
\begin{equation*}
 \norm{f_k}_{C_r^\alpha}=\norm{f_k}_\infty+r^{\gamma\alpha}[f_k]_\alpha\,.
\end{equation*}
For~$\eta>0$ let~$X_\eta$ consist of horizontal vector fields~$u$ and~$Y_\eta,Y_\eta^0$ of scalar fields~$w$ with the following respective norms finite, subject to the measurability convention below
\begin{equation}\label{eq:spaces}
 \begin{aligned}
 \norm u_{X_\eta}&=\sup_{0<t\le T}r^{-3/2-\eta}
       \big([u]_2(t)+r[\partial_z u]_2(t)\big)\,,\\
 \norm w_{Y_\eta}&=\sup_{0<t\le T}r^{-1-\eta}[w]_{C_r^\alpha}(t)\,,\qquad
 \norm w_{Y_\eta^0}=\sup_{0<t\le T}r^{-1-\eta}[w]_\infty(t)\,.
 \end{aligned}
\end{equation}
For each horizontal mode the time dependence is Borel measurable with values in~$H^1(0,\pi;\mathbb C^2)$ for~$u$ and in~$C([0,\pi];\mathbb C)$ for~$w$. We suppress the value space of these profiles when it is clear from the argument. We take pointwise suprema in time and impose no boundary condition in~\eqref{eq:spaces}.

To see completeness, fix~$(t,k)$. A Cauchy sequence in~$X_\eta$,~$Y_\eta$ or~$Y_\eta^0$ converges in that mode at time~$t$ in~$H^1$,~$C^\alpha$ or~$C$, respectively, since~$r>0$. The limits are Borel measurable in time in the indicated separable spaces~$H^1$ or~$C$, using the continuous inclusion~$C^\alpha\subset C$ for~$Y_\eta$. In the Cauchy bound for~$X_\eta$ fix the time and two independent modes for~$u$ and~$\partial_z u$. Pass to the limit in one member of the sequence and then take both mode suprema and the time supremum. This gives convergence in~$X_\eta$. The same argument with one mode gives convergence in~$Y_\eta$ and~$Y_\eta^0$.

An operator is called causal if agreement of two inputs up to any time implies agreement of the outputs up to that time. Evaluation on~$C([0,\pi])\times[0,\pi]$ is continuous, so the scalar profiles~$w_k(t,z)$ are jointly Borel measurable. For~$Y_\eta^0$ inputs we take the integrals in~\eqref{eq:K} mode by mode as scalar integrals. The estimates below give absolute majorants at each fixed time and mode. A continuous output profile is Borel measurable as a~$C([0,\pi])$-valued function of time if its evaluations on a countable dense set of heights are Borel measurable, since those evaluations determine the supremum norm.

We can now justify the layer evolution preceding~\eqref{eq:R}. On the time interval~$0\le s\le T/h^2$ use the restricted~$\bB$ norm, extending histories by zero at~$s=0$. Lemma~\ref{lem:local} applies by extension by zero beyond the interval and causality. For~$w\in Y_\eta$ we have
\begin{equation*}
 \norm{G_h(\cdot,\cdot,z)-G_h(\cdot,\cdot,z')}_{\bB} \le R_0^{1+\eta-\gamma\alpha}\norm w_{Y_\eta}|z-z'|^\alpha\,.
\end{equation*}
Indeed,~$m_s(q)=m_{h^2s}(S_j q/h)$ and the weighted H\"older seminorm of the physical mode at~$t=h^2s$ is bounded by~$r^{1+\eta-\gamma\alpha}\norm w_{Y_\eta}$. Thus for~$w\in Y_\eta$ the map~$z\mapsto\cA_h G_h(\cdot,\cdot,z)$ is continuous in the restricted~$\bB$ norm. If~$w=\cK w$, subtracting the value at~$\delta_h$ cancels every other layer on~$I_h$ and gives, in that space,
\begin{equation*}
 G_h(\cdot,\cdot,z)-G_h(\cdot,\cdot,\delta_h)
 =\int_{\delta_h}^z a_h(y)^2\cA_h G_h(\cdot,\cdot,y)\,dy\,.
\end{equation*}
Differentiating in~$z$ gives the evolution equation preceding~\eqref{eq:R}.

\begin{proposition}\label{prop:inverse}
For all sufficiently small~$\kappa$ and then sufficiently small~$\toplayer$,~$\cK:Y_\eta^0\to Y_\eta$ is bounded for~$\eta=\sigma,d$. Moreover,
\begin{equation}\label{eq:powers}
 \sum_{n=0}^\infty b_1^n\norm{(Q\cK)^n}_{Y_d\to Y_d}\le C_\kappa\,,\qquad b_1=1.002\,,
\end{equation}
uniformly for~$0<T\le1$. In particular,~$\cS=(I-Q\cK)^{-1}$ is causal and preserves the subspace of functions vanishing at both walls.
\end{proposition}

\begin{proof}
Let~$\cK_+$ be~\eqref{eq:K} with~$\cA_h^+$ in place of~$\cA_h$. Then~$|\cK w|\le\cK_+|w|$ coefficientwise. We first bound one application of either operator. Extend local histories by zero at~$s=0$ and beyond~$T/h^2$, which does not affect the time integrals up to~$T$. For a unit input in~$Y_\eta^0$, the local history in~\eqref{eq:K} is bounded by~$h^{1+\eta}s^{(1+\eta)/2}/m_s(q)$. Lemma~\ref{lem:local} bounds each layer's contribution, after multiplication by~$m_t(k)$, by
\begin{equation*}
 C_\kappa h^{1+\eta}\min(1,t/h^2)\,.
\end{equation*}
The Lipschitz constant in~$z$ has the additional factor~$h^{-\gamma}$ from~$a_h^2$. We shall use
\begin{equation}\label{eq:sum}
 \sum_h h^\nu\min(1,t/h^2)\lesssim_\nu r^\nu\qquad(0<\nu<2)\,,
\end{equation}
which follows by summing geometric series separately for~$h\le r$ and~$h>r$. Applying~\eqref{eq:sum} for~$\nu=1+\eta,1+\eta-\gamma$ and interpolating between the supremum and Lipschitz bounds proves the assertion about a single application. This argument also applies to the operator~$\cK_{\rm flat}$ obtained from~\eqref{eq:K} by setting both shifts~$\xi^{(i)}$ equal to zero.

\emph{Control of one transfer.}
We next allow a factor~$b_2=1.005$ on every application of~$\cK_+$. Choose~$\Lambda'=4.03$ and~$\Lambda=4.04$. These constants satisfy
\begin{equation*}
 4b_2<\Lambda'<\Lambda<4^{1.01}\,,\qquad \Lambda\kappa^d<1
\end{equation*}
for~$\kappa$ small, since~$\kappa^{-d}=\lambda^{1.01}$. To estimate a transfer on arbitrary lattice histories we use the positive function
\begin{equation*}
 \chi(s,q)=\exp\big(\sqrt{1+|q|^2}\big)+L_0 g(s,q)\,.
\end{equation*}
It lies in~$\bX$ and is comparable to~$\ee^{|q|}$. Since~$\ell(\chi)=2\ee^{\sqrt2}+L_0/2$, we have
\begin{equation*}
 8b_2g\ell(\chi)\le\Lambda'\chi \qquad\text{if}\qquad L_0\ge\frac{16b_2\ee^{\sqrt2}}{\Lambda'-4b_2}\,.
\end{equation*}
Fix such an~$L_0$. With~$\cT_h^+=R\exp(b_2\cA_h^+)$, we claim
\begin{equation}\label{eq:barrier}
 \cT_h^+ i_h\chi\le\Lambda i_{h/\kappa}\chi\,.
\end{equation}
By~\eqref{eq:rank} we can choose~$\kappa$ so small that
\begin{equation*}
 \norm{R\exp(b_2\cA^+)\chi-8b_2g\ell(\chi)}_{\bE}\le(\Lambda-\Lambda')/2\,.
\end{equation*}
For the change in the exponential we integrate the product rule in~$u$ to obtain
\begin{equation*}
 \exp(b_2\cA_h^+)i_h-i_h\exp(b_2\cA^+) =\int_0^{b_2}\exp((b_2-u)\cA_h^+) (\cA_h^+i_h-i_h\cA^+)\exp(u\cA^+)\,du\,.
\end{equation*}
By~\eqref{eq:shiftE} and Lemma~\ref{lem:local}, the difference applied to~$\chi$ is~$O_\kappa(h^{\beta_2})$ in~$\bE$. Since~$Ri_h=i_{h/\kappa}R$, we can make the error after~$R$ at most~$(\Lambda-\Lambda')/2$ in~$\bE$ by decreasing~$\toplayer$. Together the errors are bounded pointwise by~$(\Lambda-\Lambda')\ee^{|q|}\le(\Lambda-\Lambda')\chi$, proving~\eqref{eq:barrier}.

Write~$|f|_\chi=\sup_{s,q}|f(s,q)|/\chi(s,q)$. Positivity gives~$|\cT_h^+f|_\chi\le\Lambda |f|_\chi$. To recover the polynomial weight, split off~$R$ and write
\begin{equation*}
 \cT_h^+-R=R\cA_h^+\int_0^{b_2}\exp(u\cA_h^+)\,du\,.
\end{equation*}
For any~$\varepsilon_1>0$ the bound of Lemma~\ref{lem:local} at~$|\kappa S q|\ge b$ makes the contribution in~$\bB$ at most~$\varepsilon_1\norm f_{\bB}$ for large~$b$. At lower frequencies the same lemma gives a bound in terms of~$|f|_\chi$. Hence
\begin{equation*}
 \norm{\cT_h^+f}_{\bB} \le(\kappa+\varepsilon_1)\norm f_{\bB}+C_{\kappa,\varepsilon_1}|f|_\chi\,.
\end{equation*}
Choose~$\kappa+\varepsilon_1<\Lambda$ and~$D_0\ge C_{\kappa,\varepsilon_1}/(\Lambda-\kappa-\varepsilon_1)$. The norm~$N_\chi(f)=\max\{\norm f_{\bB},D_0|f|_\chi\}$ is uniformly equivalent to~$\norm f_{\bB}$ over the lattices and satisfies~$N_\chi(\cT_h^+f)\le\Lambda N_\chi(f)$.

\emph{Finite layers and arbitrary powers.}
The single function~$F_d(t,k,z)=r^{1+d}/m_t(k)$ dominates the unit ball of~$Y_d^0$. For any integer~$J_0\ge j_0$ let~$\cK_{+,J_0}$ be the sum in~$\cK_+$ restricted to~$j_0\le j\le J_0$. We construct a positive solution of
\begin{equation}\label{eq:major}
 U_*=F_d+b_2\cK_{+,J_0}U_*
\end{equation}
and bound it by~$C_\kappa F_d$ independently of~$J_0$. We may define~$F_d$ by the same expression for all positive times, since the equations are causal.

In the coordinates~\eqref{eq:locals} and after division by~$h$, the forcing is~$f_j(s,q)=h^d s^{(1+d)/2}/m_s(q)$. Let~$l_j$ be the contribution of the finer layers in the same units, so~$l_{J_0}=0$. Although~$f_j$ is unbounded in the weighted norm,~\eqref{eq:local} with~$L=1+d$ gives~$\norm{\cA_h^+ f_j}_{\bB}\lesssim_\kappa h^d$. Starting with the finest layer and proceeding by induction, we define the increment by
\begin{equation*}
 \Delta_j(\theta)=\int_0^{b_2\theta}\exp(u\cA_h^+)\big(\cA_h^+ l_j+\cA_h^+ f_j\big)\,du\qquad(0\le\theta\le1)\,.
\end{equation*}
The exponential acts on a vector in~$\bB$ and its series has nonnegative terms on this input. Lemma~\ref{lem:local} and the integral formula give
\begin{equation*}
 \sup_{0\le\theta\le1}\norm{\Delta_j(\theta)}_{\bB}\lesssim_\kappa\norm{l_j}_{\bB}+h^d\,.
\end{equation*}
Differentiation gives
\begin{equation*}
 \Delta_j'(\theta)=b_2\cA_h^+(l_j+f_j+\Delta_j(\theta))\,,\qquad \Delta_j(0)=0\,.
\end{equation*}
Applying~\eqref{eq:local} to the three terms on the right and integrating yields
\begin{equation*}
 m_s(q)|\Delta_j(\theta)(s,q)|\lesssim_\kappa(\norm{l_j}_{\bB}+h^d)\min(1,s)\,.
\end{equation*}
The forcing is already present at every height in~\eqref{eq:major}, so only the increments are passed to the next layer. Hence for~$j_0<j\le J_0$,
\begin{align*}
 l_{j-1}&=R(l_j+\Delta_j(1))=\cT_h^+l_j+R\int_0^{b_2}\exp(u\cA_h^+)\cA_h^+ f_j\,du\,,\\
 N_\chi(l_{j-1})&\le\Lambda N_\chi(l_j)+C_\kappa h^d\,.
\end{align*}
Dividing by~$h_{j-1}^d$ gives the factor~$\Lambda\kappa^d<1$. Induction from the finest layer yields~$N_\chi(l_j)\lesssim_\kappa h_j^d$. In physical variables set
\begin{equation*}
 U_*(t,k,z)=F_d(t,k,z)+ \sum_{j=j_0}^{J_0}h_j\Delta_j(\theta_{h_j}(z))(t/h_j^2,h_j S_j k)\,.
\end{equation*}
On~$I_{h_j}$, coarser increments vanish, and the finer ones sum to~$h_j l_j$ in local coordinates by the recursion. Thus~$U_*/h_j=f_j+l_j+\Delta_j(\theta_{h_j})$ there. Integrating the equation for~$\Delta_j'$ with~$d\theta_{h_j}=a_{h_j}^2\,dz$ gives~\eqref{eq:major}, also in the gaps where every increment is constant. Adding~$F_d$ to the sum estimated by~\eqref{eq:sum} gives
\begin{equation*}
 0\le U_*\le C_\kappa F_d
\end{equation*}
uniformly in the number of layers.

For each fixed~$n$ positivity now gives
\begin{equation*}
 b_2^n(\cK_{+,J_0})^nF_d\le U_*\le C_\kappa F_d\,.
\end{equation*}
Let~$J_0\to\infty$ at fixed~$t,k,z,n$. Monotone convergence in the scalar integrals and sums, successively for the~$n$ factors, gives the same bound for~$\cK_+^n$. Taking the supremum only now yields
\begin{equation}\label{eq:pospowers}
 \norm{\cK_+^n}_{Y_d^0\to Y_d^0}\le C_\kappa b_2^{-n}\,.
\end{equation}
This order of limits avoids any assumption of norm convergence of the layer truncations.

\emph{The upper wall.}
Write~$P_{\rm top}=I-Q$. On~$Y_d^0$ this projection has norm one, but~$E_*=\cK_+P_{\rm top}$ has norm at most~$C_\kappa\toplayer^\gamma$. Indeed,~$\cK_+$ reads~$(z/\pi)f(\pi)$ only on~$I_h$, where~$z\le2h^\gamma$. By~\eqref{eq:pospowers} the sum~$D_*=\sum_{n\ge0}b_1^n\norm{\cK_+^n}_{Y_d^0\to Y_d^0}$ is uniformly bounded. Decrease~$\toplayer$ until~$b_1\norm{E_*}D_*<1/2$. Each term in the expansion of~$(\cK_++E_*)^n$ with~$m$ factors~$E_*$ has~$m+1$ intervening powers of~$\cK_+$, allowing zero powers at either end or between successive factors. Consequently, in the same operator norm,
\begin{equation*}
 \sum_{n\ge0}b_1^n\norm{(\cK_++E_*)^n} \le D_*\sum_{m\ge0}(b_1\norm{E_*}D_*)^m\le2D_*\,.
\end{equation*}
For~$n\ge1$, the modulus of~$(Q\cK)^nf$ is bounded pointwise by~$(I+P_{\rm top})(\cK_++E_*)^{n-1}\cK_+|f|$. This proves the weighted summability on~$Y_d^0$. Use the first part of the proof on the outermost factor~$Q\cK:Y_d^0\to Y_d$ and the inclusion~$Y_d\subset Y_d^0$ on the input to obtain~\eqref{eq:powers}. The inverse is the norm convergent sum of the powers. Each positive power is causal and vanishes at both walls, which proves the last assertion.
\end{proof}

\subsection{A nonzero solution of the homogeneous equation}

We now use the eigenfunction before applying the inverse. This order is important because the eigenfunction gives a term of precisely the slower decay rate.

\begin{proposition}\label{prop:mode}
Assume the hypotheses of Proposition~\ref{prop:inverse}. There exists a real~$w_{\lin}\in Y_\sigma\setminus Y_d$ satisfying
\begin{equation}\label{eq:mode}
 w_{\lin}=Q\cK w_{\lin}\,,\qquad \norm{w_{\lin}}_{Y_\sigma}\le C_\kappa\,.
\end{equation}
It vanishes at both walls and has zero horizontal mean. In each~$I_h$ its leading term before the upper wall correction is
\begin{equation}\label{eq:star}
 w^*_k(t,z)=h^{1+\sigma}H_{\theta_h(z)}(t/h^2,hS_j k)\,.
\end{equation}
Extend~$w^*$ by constants in the gaps and above the highest layer, and set~$w^*_k(t,0)=0$. Then
\begin{equation*}
 w_{\lin}-Qw^*\in Y_d\,,\qquad \norm{w_{\lin}-Qw^*}_{Y_d}\le C_\kappa
\end{equation*}
uniformly for~$0<T\le1$.
\end{proposition}

\begin{proof}
At fixed~$(t,k)$, the values in~\eqref{eq:star} at the upper endpoint of~$I_{\kappa h}$ and the lower endpoint of~$I_h$ agree, since
\begin{equation*}
 (\kappa h)^{1+\sigma}H_1(s/\kappa^2,\kappa S q) =h^{1+\sigma}\kappa^\sigma\lambda H(s,q)=h^{1+\sigma}H(s,q)\,.
\end{equation*}
At the lower wall~\eqref{eq:profile} gives the asserted zero limit. In each layer differentiate~\eqref{eq:star} with respect to~$\theta_h$, obtaining~$h^{1+\sigma}\cA H_{\theta_h}$. The weighted increment over any part of the layer is bounded by~$C_\kappa h^{1+\sigma}\min(1,t/h^2)$ by Lemma~\ref{lem:local}. Its vertical derivative costs a further factor~$C h^{-\gamma}$. Since~$1/h$ is an integer, the shifts with zero spread preserve~$h\Z^2$. Thus the derivative in~$z$ agrees with the integrand for~$\cK_{\rm flat}$ on this layer. Summing first over finitely many layers and then sending the lowest endpoint to zero by~\eqref{eq:profile} and~\eqref{eq:sum} gives~$w^*=\cK_{\rm flat}w^*$ and~$\norm{w^*}_{Y_\sigma}\le C_\kappa$, with the interpolation used in the proof of Proposition~\ref{prop:inverse}.

Put~$w_e=Qw^*$. Its error is
\begin{equation}\label{eq:defect}
 (I-Q\cK)w_e=Q(\cK_{\rm flat}-\cK)w^*+Q\cK(I-Q)w^*\,.
\end{equation}
In the first term of~\eqref{eq:defect} apply~\eqref{eq:shiftB} to~$H_{\theta_h(y)}$ at each~$y\in I_h$. This improves the increment estimate by~$h^{\beta_2}$. In the second term the input on~$I_h$ is~$(y/\pi)w^*(t,\pi)$, giving the gain~$h^\gamma$ in the single application estimate. In both cases the vertical derivative of the primitive costs~$C h^{-\gamma}$, and~$Q$ is uniformly bounded on~$C_r^\alpha$. For~$\nu=1+\sigma+\beta_2$ and~$\nu=1+\sigma+\gamma$ we use~\eqref{eq:sum} with exponent~$\nu$ for increments and~$\nu-\gamma$ for derivatives. Interpolation as in the proof of Proposition~\ref{prop:inverse} gives
\begin{equation*}
 \norm{(I-Q\cK)w_e}_{Y_d}\le C_\kappa R_0^{\sigma+\beta_2-d}\,.
\end{equation*}
We can therefore set
\begin{equation}\label{eq:corrected}
 w_{\lin}=w_e-\cS(I-Q\cK)w_e\,.
\end{equation}
The inverse acts only on the defect in~$Y_d$. Applying~$I-Q\cK$ to~\eqref{eq:corrected} therefore gives zero, and the norm bound follows from~\eqref{eq:powers} and the inclusion~$Y_d\subset Y_\sigma$. The Fourier symmetry follows from that of~$H$ and conjugation in~\eqref{eq:kernel}, reversing~$\epsilon,\xi^{(1)},\xi^{(2)},q$. The boundary values and horizontal mean follow from~\eqref{eq:mode} and the factor~$q_1^2$.

Since~$\ell(H)=1$, symmetry gives~$s_0>0$ with~$H(s_0,e_2)\ne0$. Taking~$k_j=S_j e_2/h_j$ we obtain
\begin{equation}\label{eq:sample}
 h_j^{-1-\sigma}(w_{\lin})_{k_j}(s_0h_j^2,\delta_{h_j})\longrightarrow H(s_0,e_2)\,.
\end{equation}
Indeed, after division by~$h_j^{1+\sigma}$ the upper wall correction costs~$O(h_j^\gamma)$ and the term in~$Y_d$ costs~$O(h_j^{d-\sigma})$. This excludes membership in~$Y_d$.
\end{proof}

\section{Solutions with a common initial value}\label{sec:solutions}

We return to the heat integrals in~\eqref{eq:mild}. The approximation of the linear terms gains the power~$c_0$ defined in~\eqref{eq:exponents}. Since~$\sigma+c_0>d$, the error lies in the domain of the inverse in Proposition~\ref{prop:inverse}.

\subsection{The two linear terms}

We compare~$\cL\cD_c$ with~$Q\cK$ by estimating the errors in the inner and outer heat integrals separately. In a heat integral at time~$t$ we write~$l=\sqrt\tau$ and~$\wt=t-\tau$, where~$\tau$ is the integration variable. For~$k,k'\in\Z^2$, the inequality
\begin{equation}\label{eq:weights}
 m_t(k)\le(1+\sqrt\wt\,|k|)^P m_\tau(k-k')m_\tau(k')
\end{equation}
follows by~$\sqrt t\le\sqrt\tau+\sqrt\wt$ and the triangle inequality. Half the horizontal heat exponent absorbs the first factor. The sum of the absolute horizontal coefficients in~\eqref{eq:layer}, after removing~$\sqrt{K/h}\,a_h(z)$ and inserting~$m_\tau$, is bounded by~$C\ee^{-c\tau/h^2}$. We decrease~$c>0$ as needed to absorb fixed polynomials. Splitting the scales at~$h=l$ gives
\begin{equation}\label{eq:hsum}
 \sum_h h^{-\nu}\ee^{-c\tau/h^2}\lesssim_\nu l^{-\nu}\qquad(\nu>0)\,.
\end{equation}

\begin{lemma}\label{lem:heat}
Let~$\eta=\sigma$ or~$d$. For~$w\in Y_\eta$ we have
\begin{align}
 \norm{\cD_c w}_{X_\eta}
 +\sup_{0<t\le T}r^{-3/2-\eta-c_0}[(\cD_c-\cD_0)w]_2(t)
 &\lesssim\norm w_{Y_\eta}\,,\label{eq:inner}\\
 \norm{(\cL\cD_c-Q\cK)w}_{Y_{\eta+c_0}}
 &\lesssim\norm w_{Y_\eta}\,.\label{eq:outer}
\end{align}
Moreover, for~$\zeta=\eta$ or~$\eta+c_0$ and every~$u$ with Borel~$L^2(0,\pi;\mathbb C^2)$-valued coefficients and finite right-hand side,
\begin{equation}\label{eq:Lbound}
 \norm{\cL u}_{Y_\zeta}\lesssim\sup_{0<t\le T}r^{-3/2-\zeta}[u]_2(t)\,.
\end{equation}
All constants are independent of~$T\le1$.
\end{lemma}

\begin{proof}
\emph{The differentiated heat integral.}
Assume~$\norm w_{Y_\eta}\le1$. Fix~$n=\pm\kappa/h$. For~$j=1,2$ and~$f\in C^\alpha([0,\pi])$ supported on~$I_h$, we claim
\begin{equation}\label{eq:carrier}
 \norm{\partial_z^j D_\wt(f\ee^{\ii nz})-(\ii n)^j\ee^{-\wt n^2}f\ee^{\ii nz}}_{L^2(0,\pi)} \lesssim \delta_h^{1/2}\wt^{(\alpha-j)/2}[f]_\alpha\,.
\end{equation}
Extend~$f$ by zero to the other half of the circle, calling the result~$f_0$. The odd extension of the input is~$f_0(z)\ee^{\ii nz}-f_0(-z)\ee^{-\ii nz}$. Convolve on the line with the derivative~$p_\wt^{(j)}$ of the one-dimensional heat kernel~$p_\wt(b)=(4\pi\wt)^{-1/2}\ee^{-b^2/(4\wt)}$, using periodic extensions. Separate the constant and difference terms by writing
\begin{equation*}
 f_0(z-b)=f_0(z)+\big(f_0(z-b)-f_0(z)\big)
\end{equation*}
and similarly for the reflected factor. The constant term of the reflected factor vanishes on the positive half of the circle. The other constant term gives the multiplier in~\eqref{eq:carrier}, since
\begin{equation*}
 \int_\R p_\wt^{(j)}(b)\ee^{-\ii nb}\,db=(\ii n)^j\ee^{-\wt n^2}\,.
\end{equation*}
The union of the translated and original supports has length at most~$2\delta_h$. Thus the two differences are bounded in~$L^2(\T)$ by~$C\delta_h^{1/2}|b|^\alpha[f]_\alpha$. Integration against~$|p_\wt^{(j)}|$ proves~\eqref{eq:carrier}.

Apply this estimate to~$a(z/\delta_h)$ times the input coefficient of~$w$ at time~$\tau$. The weighted H\"older seminorm of this product is at most~$C(h^{-\gamma\alpha}+l^{-\gamma\alpha})l^{1+\eta}$. Multiplying by~$C h^{-1/2}\delta_h^{-1/2}$ and using~\eqref{eq:weights} and~\eqref{eq:hsum}, we bound the total error in the weighted vertical~$L^2$ norm by
\begin{align*}
 &C\int_0^t\wt^{(\alpha-j)/2}l^{1+\eta}
    \sum_h h^{-1/2}(h^{-\gamma\alpha}+l^{-\gamma\alpha})\ee^{-c\tau/h^2}\,d\tau\\
 &\qquad\lesssim\int_0^t\wt^{(\alpha-j)/2}l^{1/2+\eta-\gamma\alpha}\,d\tau
 \lesssim r^{5/2+\eta-j+c_0}\,.
\end{align*}
The multiplier terms are bounded by~$C\int_0^t l^{1/2+\eta-j}\,d\tau\lesssim r^{5/2+\eta-j}$. For~$j=2$ the two endpoint powers are integrable since~$\alpha>0$ and~$-3/2+\eta>-2$. Thus one may first restrict to~$\wt$ bounded away from zero and then pass to the limit in~$L^2$ for the distributional derivative. With the minus sign in~\eqref{eq:DL}, the main term for~$j=1$ is exactly~\eqref{eq:D0}. The estimate for~$j=2$ controls~$\partial_z\cD_c w$ directly. This proves~\eqref{eq:inner} without differentiating~$w$ or~$\cD_0w$.

\emph{The outer heat integral.}
For~$b_h=h^{-1/2}a_h\ee^{\pm\ii\kappa z/h}$ and~$F=\Jo(b_h f)$, the Cauchy--Schwarz inequality gives
\begin{equation}\label{eq:primitive}
 \norm F_\infty+\delta_h^{1/2}[F]_{1/2}\lesssim h^{-1/2}\norm f_2\,.
\end{equation}
Indeed, the supremum uses~$\norm{b_h}_2$ and the seminorm uses~$\norm{b_h}_\infty$. The linear correction in~$\Jo$ satisfies the same bounds. Since~$F$ vanishes at both endpoints, its odd extension preserves these bounds up to a constant, as does~$D_\wt F$. Interpolation gives the factor~$1+(r/h)^{\gamma\alpha}$ in the~$C_r^\alpha$ norm. For unit right side in~\eqref{eq:Lbound}, use~\eqref{eq:hsum} and then, for each~$k$, use
\begin{equation}\label{eq:two}
 \int_0^t |k|^2\ee^{-\wt|k|^2/2}l^{1+\zeta} (1+(r/l)^{\gamma\alpha})\,d\tau\lesssim r^{1+\zeta}\,.
\end{equation}
Here~$1+\zeta-\gamma\alpha>0$ and the integral of the horizontal kernel is at most~$2$. Taking the supremum in~$k$ after integration proves~\eqref{eq:Lbound}. In particular, this argument applies to the error in~\eqref{eq:inner} with~$\zeta=\eta+c_0$.

For~\eqref{eq:outer} we use the decomposition
\begin{equation*}
 \cL\cD_c-Q\cK=\cL(\cD_c-\cD_0)+(\cL-\cL_0)\cD_0+\mathcal R_{\rm same}\,.
\end{equation*}
We justify the exchanges of sums and integrals in the layer calculation of Sect.~\ref{sec:layers}. For each horizontal mode~$k$ let~$(A_h^\sharp)_k$ denote the sum of the moduli of the waves in~\eqref{eq:layer} contributing to that mode. Define~$(D_h^\sharp)_k$ from~\eqref{eq:D0} by taking the modulus of each integrand, including its prefactor, before integrating and summing. In physical time~$x$ the factor multiplying the input coefficient of~$w$ in each inner integral has vertical~$L^2$ norm at most~$C h^{-3/2}\mu_h(\xi)$. Thus~\eqref{eq:weights} and~\eqref{eq:hsum} give
\begin{align*}
 \sum_h[D_h^\sharp]_2(\tau)
 &\lesssim\int_0^\tau x^{(1+\eta)/2}\sum_h h^{-3/2}\ee^{-cx/h^2}\,dx
 \lesssim l^{3/2+\eta}\,,\\
 \sum_h |A_h^\sharp|_2(\tau)[D_h^\sharp]_2(\tau)
 &\lesssim\left(\sum_h h^{-1/2}\ee^{-c\tau/h^2}\right)
                  \sum_h[D_h^\sharp]_2(\tau)
 \lesssim l^{1+\eta}\,.
\end{align*}
For either tensor order, the absolute column integrals in~$\Jo$ are bounded in the weighted supremum over modes by twice the sum on the second line. Indeed, use~$m_\tau(k)\le m_\tau(k-k')m_\tau(k')$ in the convolution and Cauchy--Schwarz in height for both~$J$ and its linear correction. At fixed~$k$ the remaining integral is bounded by
\begin{equation*}
 C\int_0^t |k|^2\ee^{-\wt|k|^2/2}l^{1+\eta}\,d\tau\le 2C r^{1+\eta}\,.
\end{equation*}
This proves absolute convergence before summation over the signs and permits the exchanges by Fubini's theorem.

For~$(\cL-\cL_0)\cD_0w$ we estimate the cost of replacing~$D_\wt$ by the identity. By translation of the odd extension and interpolation,
\begin{equation*}
 \norm{(D_\wt-I)F}_{C_r^\alpha} \lesssim (r^{1/2}+r^{\gamma\alpha+1/2-\alpha})[F]_{1/2}\,.
\end{equation*}
Indeed, the two bounds before interpolation are
\begin{align*}
 \norm{(D_\wt-I)F}_\infty
 &\lesssim [F]_{1/2}\int_\R p_\wt(b)|b|^{1/2}\,db\lesssim\wt^{1/4}[F]_{1/2}\,,\\
 [(D_\wt-I)F]_{1/2}&\lesssim [F]_{1/2}\,.
\end{align*}
Interpolating with parameter~$2\alpha$ gives~$\wt^{1/4-\alpha/2}$ in the seminorm of order~$\alpha$. By~\eqref{eq:primitive},~\eqref{eq:hsum} and~$[\cD_0w]_2(\tau)\lesssim l^{3/2+\eta}$, the remaining power in~\eqref{eq:two} is~$l^{1+\eta-\gamma/2}$. Since~$l\le r$, the two terms give the bound
\begin{equation*}
 [(\cL-\cL_0)\cD_0w]_{C_r^\alpha}(t)
 \lesssim r^{1+\eta}\big(r^{(1-\gamma)/2}+r^{(1-\gamma)(1/2-\alpha)}\big)\,.
\end{equation*}
The smaller gain is~$(1-\gamma)(1/2-\alpha)>c_0$.

\emph{Waves with the same vertical sign.}
The products left after removing the outer vertical heat flow are supported in a single common layer before applying~$\Jo$. Opposite signs give~$Q\cK w$ by~\eqref{eq:kernel} and~\eqref{eq:K}. For the terms in~$\mathcal R_{\rm same}$ set~$\epsilon_1=\epsilon_2=\epsilon$, so that~$p^{(i)}=\epsilon m_i e_2+\xi^{(i)}$. For each such sign write the corresponding part of~$m_\tau(k)(T_h)_k(\tau,z)$ as~$\ee^{2\ii\epsilon\kappa z/h}F_h(z)$. Suppressing the dependence on~$\tau,k,\epsilon$, we have
\begin{equation}\label{eq:slow}
 \norm{F_h}_\infty\le B_h\,,\quad [F_h]_\alpha\lesssim B_h(h^{-\gamma\alpha}+l^{-\gamma\alpha})\,,\quad B_h\delta_h\lesssim h^{-2}l^{3+\eta}\ee^{-c\tau/h^2}\,.
\end{equation}
The amplitude in~\eqref{eq:D0} in physical integration time~$x$ is bounded, after summation and removal of the phase, by
\begin{equation*}
 C h^{-3/2}\delta_h^{-1/2}\ee^{-c\tau/h^2} \int_0^\tau x^{(1+\eta)/2}\,dx\,.
\end{equation*}
The exponential uses the inner heat factor~$\ee^{-\kappa^2(\tau-x)/h^2}$ as well as the decay of the inner wave. In particular, for physical wave vectors~$P_i=S_jp^{(i)}/h$, the horizontal weights satisfy
\begin{equation*}
 m_\tau(k)\le m_\tau(P_1)(1+\sqrt{\tau-x}\,|k-P_1|)^P m_x(P_2)m_x(k-P_1-P_2)\,.
\end{equation*}
The second factor is absorbed by the inner horizontal heat kernel. A H\"older difference costs~$h^{-\gamma\alpha}$ on either cutoff. For the difference on the input the time integral becomes
\begin{equation*}
 \int_0^\tau x^{(1+\eta-\gamma\alpha)/2}\,dx
 =\frac{2l^{3+\eta-\gamma\alpha}}{3+\eta-\gamma\alpha}\,.
\end{equation*}
Multiplication by the outer amplitude~$C h^{-1/2}\delta_h^{-1/2}$ proves~\eqref{eq:slow}.

Intersect an interval of length~$a_0$ with~$I_h$. On each complete period of length~$\pi h/\kappa$ subtract the value of~$F_h$ at its left endpoint. The integral of that constant times the phase is zero and the difference is bounded by~$(\pi h/\kappa)^\alpha[F_h]_\alpha$. The two end pieces have total length at most~$\min(a_0,2\pi h/\kappa)$. Thus the modulus of the integral over the interval is bounded by
\begin{equation*}
 C_\kappa B_h\big(\min(a_0,h)+\min(a_0,\delta_h)h^\alpha (h^{-\gamma\alpha}+l^{-\gamma\alpha})\big)\,.
\end{equation*}
For increments divide by~$a_0^\alpha$ and use~$\sup_{a_0>0}a_0^{-\alpha}\min(a_0,b)=b^{1-\alpha}$ with~$b=h,\delta_h$. The linear correction is bounded in~$C_r^\alpha$ by a constant times the modulus of the full column integral. The resulting~$C_r^\alpha$ bound is
\begin{equation*}
 C_\kappa B_h\delta_h\big\{h^{1-\gamma}+r^{\gamma\alpha}h^{1-\alpha-\gamma} +(1+(r/h)^{\gamma\alpha})h^\alpha(h^{-\gamma\alpha}+l^{-\gamma\alpha})\big\}\,.
\end{equation*}
After summation by~\eqref{eq:hsum} the three terms are bounded, respectively, by a constant times
\begin{equation*}
 l^{2+\eta-\gamma}\,,\qquad r^{\gamma\alpha}l^{2+\eta-\alpha-\gamma}\,,\qquad l^{1+\eta+c_0}(1+(r/l)^{\gamma\alpha})\,.
\end{equation*}
All powers of~$l$ are positive. Integration as in~\eqref{eq:two} gives gains of~$1-\gamma$,~$(1-\gamma)(1-\alpha)$ and~$c_0$ over~$r^{1+\eta}$. This proves~\eqref{eq:outer}.
\end{proof}

\subsection{Estimates for the remaining fluxes}

The remaining linear terms gain a positive power of time in the output norms. We estimate them together with the background terms and the quadratic products. Write the right sides of~\eqref{eq:mild} as~$\cD_c w+\mathcal F(u,w)$ and~$\cL u+\mathcal G(u,w)$, respectively. Put
\begin{align*}
 \mathcal F_0&=\VV(U\otimes U,LU)-\HN DU\,,&
 \mathcal G_0&=\WW(U\otimes U,LU)-\HD DL\,.
\end{align*}
Since~$U=A-M$, expansion gives
\begin{equation}\label{eq:remainder}
 \begin{aligned}
 \mathcal F(u,w)&=\mathcal F_0+\VV(T_1,C_1)\,,&
 \mathcal G(u,w)&=\mathcal G_0+\WW(T_2,C_2)\,,\\
 T_1&=U\otimes u+u\otimes U+u\otimes u\,,&
 C_1&=Lu-wM+wu\,,\\
 T_2&=-M\otimes u-u\otimes M+u\otimes u\,,&
 C_2&=wU+Lu+wu\,.
 \end{aligned}
\end{equation}
The absence of~$wA$ in~$C_1$ and of the two products of~$A$ with~$u$ in~$T_2$ is what gives the following improvement in the time powers.

\begin{lemma}\label{lem:fluxes}
Let~$\eta$ be either~$\sigma$ or~$d$, and take~$(u,w)\in X_\eta\times Y_\eta$ with~$w$ vanishing at both walls. Put~$N=\norm u_{X_\eta}+\norm w_{Y_\eta}$. The following bounds hold uniformly for~$0<t\le T\le1$.
\begin{align}
 [\mathcal F_0]_2+r[\partial_z\mathcal F_0]_2&\lesssim r^{7/4}\,,\qquad
 [\mathcal G_0]_{C_r^\alpha}\lesssim r^{13/12}\,,\label{eq:zero}\\
 [\VV(T_1,C_1)]_2+r[\partial_z\VV(T_1,C_1)]_2
 &\lesssim r^{3/2}(Nr^{\eta+1/3}+N^2r^{2\eta})\,,\label{eq:nonV}\\
 [\WW(T_2,C_2)]_{C_r^\alpha}
 &\lesssim r(Nr^{\eta+1/3-c_0}+N^2r^{2\eta-c_0})\,.\label{eq:nonW}
\end{align}
For the difference of two outputs in~\eqref{eq:nonV} and~\eqref{eq:nonW} the same bounds hold with~$N,N^2$ replaced by~$N_\Delta,(N+\widetilde N)N_\Delta$, respectively, where~$\widetilde N$ denotes the norm of the second input and~$N_\Delta$ the norm of the input difference.
\end{lemma}

\begin{proof}
For~$1/p=1/a+1/b$ with~$p\ge1$, convolution gives
\begin{equation}\label{eq:products}
 [fg]_p\le |f|_a[g]_b\,,\qquad [fg]_p\lesssim r^{-2}[f]_a[g]_b\,.
\end{equation}
For the first bound use submultiplicativity of~$m_t$. For the second, one frequency has length at least~$|k|/2$, and the reciprocal weights of the other sum to~$O(r^{-2})$. For~$g\in H^1(0,\pi)$ choose a point at which~$|g|^2$ is at most its average. Integrating~$(|g|^2)'$ from there gives
\begin{equation*}
 \norm g_\infty^2\le \pi^{-1}\norm g_2^2+2\norm g_2\norm{\partial_zg}_2\,.
\end{equation*}
Applied to each~$u_k$, this yields~$[u]_\infty\lesssim Nr^{1+\eta}$.

We record the heat estimate used below. If~$\theta>-2$,~$0\le j<2$,~$m\ge0$ and~$m+j\le2$, then
\begin{equation}\label{eq:heatint}
 \int_0^t |k|^m\ee^{-\wt|k|^2/2}\wt^{-j/2}l^\theta\,d\tau \lesssim r^{\theta+2-m-j}\,.
\end{equation}
On~$\tau\le t/2$ the first two factors are bounded by~$C r^{-m}$. On the remaining interval use~$l\asymp r$ and set~$\wt=r^2x$. The integral of~$(r|k|)^m\ee^{-x(r|k|)^2/2}x^{-j/2}$ over~$(0,1/2)$ is uniformly bounded by splitting at~$r|k|=1$ and rescaling in the larger case. With~\eqref{eq:weights} this treats~$m$ horizontal derivatives and either zero or one vertical derivative in~$L^2$. For an~$L^\infty$ input we may take~$j=\alpha$ for the vertical H\"older seminorm, by interpolation of the Gaussian bounds. If the odd input is already H\"older continuous across the walls we can instead propagate its seminorm with~$j=0$.

\emph{Terms depending only on the background.}
Write~$M_h,L_h$ for the contributions of~$A_h$ in~\eqref{eq:background}, and put~$\mu=2/3$,~$\nu=1/2$. Suppressing the common factor~$C\ee^{-ct/h^2}$, we have
\begin{equation}\label{eq:one}
 |A_h|_2\lesssim h^{-1/2}\,,\qquad |A_h|_\infty\lesssim h^{-\mu}\,,\qquad |L_h|_\infty\lesssim h^{-\nu}\,.
\end{equation}
By the atom bound in the proof of Lemma~\ref{lem:data}, passing from the sum to the supremum over the modes gains a factor~$h^{d_0}$ in each estimate, where~$d_0=2-\beta_1-\beta_2=7/4$. To estimate~$L_h$ and~$DL_h$, put~$n=\epsilon\kappa/h$. For~$b=0,1,2$, integration by parts gives
\begin{align*}
 \int_0^z a_h^{(b)}(y)\ee^{\ii ny}\,dy
 &=\frac{a_h^{(b)}(z)\ee^{\ii nz}}{\ii n}
   -\frac1{\ii n}\int_0^z a_h^{(b+1)}(y)\ee^{\ii ny}\,dy\,,\\
 \sup_z\left|\int_0^z a_h^{(b)}(y)\ee^{\ii ny}\,dy\right|
 &\le\frac h\kappa\big(\norm{a_h^{(b)}}_\infty+\norm{a_h^{(b+1)}}_1\big)
 \lesssim h\delta_h^{-b-1/2}\,.
\end{align*}
The lower endpoint term vanishes by support. At~$z=\pi$ both endpoint terms vanish at every order, so each further integration by parts gains~$h^{1-\gamma}$ up to a constant. This bounds~$M_h$ and any fixed number of its derivatives by~$O(h^b)$ in the summed norms for every~$b>0$. For~$L_h=-\dv\Jo A_h$ the bound with~$b=0$ also controls the linear correction. The divergence costs~$h^{-1+\beta_1}$ and~$\mu-\beta_1=\nu$. The operator~$D$ replaces~$a_h$ by
\begin{equation*}
 -2\ii\epsilon(\kappa/h)a_h'-a_h''
\end{equation*}
in~\eqref{eq:layer}. The derivatives~$\partial_z A_h$ vanish at both walls. Consequently,
\begin{equation*}
 \Jo\partial_z^2 A_h=\partial_z A_h=\partial_z^2\Jo A_h\,,\qquad DL_h=-\dv\Jo DA_h\,.
\end{equation*}
The estimates with~$b=1,2$ give the relative cost~$h^{-1}\delta_h^{-1}+\delta_h^{-2}\lesssim h^{-1-\gamma}$ for this primitive and for~$DA_h$ in~\eqref{eq:one}. Each ordinary spatial derivative costs at most~$C h^{-1}$.

Since~$\dv U+\partial_z L=0$ and~$LU$ vanishes at the walls, we have~$\partial_zD_s(LU)=N_s\partial_z(LU)$ and can combine the two fluxes in~$\mathcal F_0$ before estimating. We obtain~$\mathcal F_0=\HN f_0$,~$\mathcal G_0=\HD g_0$, where
\begin{align*}
 f_0&=-DU-(U\cdot\nabla_H)U-L\partial_z U+G\dv\av{U\otimes U}\,,\\
 g_0&=-DL+\Jo\ddv(U\otimes U)+\dv(LU)\,.
\end{align*}
We list the exponents~$b$ for which each indicated norm at time~$t$ is~$O(r^b)$. In the second array~$\dot C^\alpha$ denotes just the seminorm.
\begin{equation*}
 \begin{gathered}
 \begin{array}{c|ccccc}
 &DU&(A\cdot\nabla_H)A& L\partial_z A&G\dv\av{A\otimes A}
        &\text{terms with }M\\ \hline
 [\,\cdot\,]_2 &-1/12&-1/4&-1/4&-1/12&0
 \end{array}\\[6pt]
 \begin{array}{c|ccccc}
 &DL&\Jo\ddv(A\otimes A)&\dv(LA)&\Jo\ddv(M\otimes A)&\dv(LM)\\ \hline
 [\,\cdot\,]_\infty&-1/12&-11/12&-5/12&-3/4&0\\
 {[\,\cdot\,]_{\dot C^\alpha}}&-1/12-\alpha&-11/12-\gamma\alpha&
             -5/12-\alpha&-3/4&0
 \end{array}
 \end{gathered}
\end{equation*}
Here are the calculations. For products involving two scales use the supremum estimate on the finer layer and the sum on the coarser one. For positive costs~$\nu_1,\nu_2$ the sum over~$h'\ge h$ of~$h^{d_0-\nu_1}(h')^{-\nu_2}$ is bounded by~$C h^{d_0-\nu_1-\nu_2}$, retaining the finer heat exponential. Derivatives of products cost at most the finer frequency. Negative resulting exponents are summed by~\eqref{eq:hsum} and strictly positive ones give bounded sums. The two factors of~$A$ can meet only at equal scales. There each contracted horizontal derivative costs~$h^{-1+\beta_1}$.

For~$DU,DL$ the exponent is~$d_0-1/2-1-\gamma$. For~$(A\cdot\nabla_H)A$ and~$L\partial_z A$ the exponents are~$d_0-\mu-1/2-1+\beta_1$ and~$d_0-\nu-3/2$. In the latter product the primitive in~$L$ can extend outside its layer. The two scale orderings give
\begin{align*}
 [L\partial_z A]_2
 &\lesssim \sum_h \ee^{-ct/h^2}\sum_{h'\ge h}
  \big(h^{d_0-\nu}(h')^{-3/2}+h^{d_0-3/2}(h')^{-\nu}\big)\\
 &\lesssim\sum_h \ee^{-ct/h^2}h^{d_0-\nu-3/2}
 \lesssim r^{-1/4}\,.
\end{align*}
The pressure uses two vertical~$L^2$ bounds, giving~$d_0-1-1+\beta_1$. For the terms containing~$M$ we use~$|M|_\infty+|\nabla_H M|_\infty\lesssim1$ and~$\partial_z M=0$. The single-mode gain gives
\begin{equation*}
 [A]_2+[\nabla_H A]_2\lesssim\sum_h h^{d_0}h^{-3/2}=\sum_h h^{1/4}\lesssim1\,.
\end{equation*}
The first inequality in~\eqref{eq:products} now bounds the mixed terms in~$f_0$, including the pressure terms since vertical averaging is bounded on~$L^2$. The terms with two factors of~$M$ are bounded directly.

For~$\Jo\ddv(A\otimes A)$ the supremum exponent is~$d_0-1-2+2\beta_1$. A vertical derivative of the primitive replaces the two~$L^2$ bounds by two supremum bounds, at cost~$h^{-(2\mu-1)}=h^{-\gamma}$. Interpolating on each layer costs~$h^{-\gamma\alpha}$ in the seminorm. For~$\dv(LA)$ the two scale orderings contribute
\begin{equation*}
 \sum_{h'\ge h} h^{-1}
 \big(h^{d_0-\nu}(h')^{-\mu}+h^{d_0-\mu}(h')^{-\nu}\big)
 \lesssim h^{d_0-\nu-\mu-1}\,,
\end{equation*}
with the common factor~$\ee^{-ct/h^2}$ suppressed. One vertical derivative costs at most~$h^{-1}$, hence interpolation costs~$h^{-\alpha}$. The same seminorm cost applies to~$DL_h$.

For the mixed terms,~$|\nabla_H^i M|_\infty\lesssim1$ for~$0\le i\le2$, while
\begin{equation*}
 [\nabla_H^2 A]_2\lesssim\sum_h h^{d_0-1/2-2}\ee^{-ct/h^2}\lesssim r^{-3/4}\,.
\end{equation*}
Since~$\norm{\Jo f}_\infty+[\Jo f]_{1/2}\lesssim\norm f_2$, this proves both bounds for~$\Jo\ddv(M\otimes A)$ and the reversed order. The primitive with two factors of~$M$ is zero. Interpolating before summation gives
\begin{equation*}
 [\dv(LM)]_{\dot C^\alpha}\lesssim\sum_h h^{d_0-\nu-1-\alpha}\lesssim1
\end{equation*}
since~$d_0-\nu-1-\alpha>0$.

All terms in~$g_0$ vanish at the endpoints. The tables give~$[f_0]_2\lesssim r^{-1/4}$ and
\begin{equation*}
 [g_0]_\infty\lesssim r^{-11/12}\,,\qquad
 [g_0]_{\dot C^\alpha}\lesssim r^{-11/12-\gamma\alpha}\,.
\end{equation*}
Apply~\eqref{eq:heatint} with~$m=0$ and~$j=0,1$ to~$f_0$, multiplying the derivative bound by~$r$. This gives~$r^{2-1/4}=r^{7/4}$. For~$g_0$ propagate the odd extension and its seminorm with~$j=0$. The weighted seminorm is bounded by~$C r^{\gamma\alpha}r^{2-11/12-\gamma\alpha}=C r^{13/12}$, which proves~\eqref{eq:zero}.

\emph{The horizontal momentum flux.}
By~\eqref{eq:products} and~\eqref{eq:one},
\begin{align*}
 [T_1]_2&\lesssim Nr^{3/2+\eta-\mu}+N^2r^{1/2+2\eta}\,,\\
 [C_1]_2&\lesssim Nr^{1+\eta}+N^2r^{1/2+2\eta}=:D_1(r)\,.
\end{align*}
For~$Lu$ we used~$3/2-\nu=1$, and for~$wM$ the uniform bound on~$M$. In~\eqref{eq:heatint} take~$m=1$,~$j=0,1$ for~$T_1$, since~$\PP$ is bounded on each mode in~$L^2$. Take~$m=0$,~$j=1$ for~$C_1$. There remains~$\partial_z^2\HD C_1$, for which~\eqref{eq:heatint} does not apply.

Extend~$u,M$ evenly and~$L,w$ oddly to the circle. For~$\Delta_b f=f(\cdot-b)-f$ we obtain
\begin{equation}\label{eq:translate}
 \sup_k m_t(k)\norm{\Delta_b(C_1)_k}_{L^2(\T)} \lesssim |b|^\alpha r^{-\alpha}D_1(r)\,.
\end{equation}
Indeed, interpolate the two translation bounds~$2\norm{u_k}_2$ and~$|b|\norm{\partial_z u_k}_2$ on the circle. For~$L$ interpolate the summed bounds~$C r^{-\nu}$ and~$C|b|r^{-\nu-1}$. The zero endpoint values of~$w$ give an odd extension with~$[\Delta_b w]_\infty\lesssim N|b|^\alpha r^{1+\eta-\gamma\alpha}$, and~$\Delta_b M=0$. Using circle norms for the extended profiles, difference one factor at a time in~\eqref{eq:products} to get
\begin{align*}
 [\Delta_b(Lu)]_2&\lesssim |b|^\alpha N r^{3/2+\eta-\nu-\alpha}\,,\\
 [\Delta_b(wM)]_2&\lesssim |b|^\alpha N r^{1+\eta-\gamma\alpha}\,,\\
 [\Delta_b(wu)]_2&\lesssim |b|^\alpha N^2 r^{-2}r^{1+\eta}r^{3/2+\eta}
                     (r^{-\gamma\alpha}+r^{-\alpha})\,.
\end{align*}
Since~$\nu=1/2$ and~$r^{-\gamma\alpha}\le r^{-\alpha}$, this gives~\eqref{eq:translate}. In the convolution with~$p_\wt''$ subtract the untranslated profile, using
\begin{equation*}
 \int_\R p_\wt''(b)\,db=0\,,\qquad
 \int_\R |p_\wt''(b)|\,|b|^\alpha\,db=C_\alpha\wt^{-1+\alpha/2}\,.
\end{equation*}
Thus
\begin{equation*}
 [\partial_z^2\HD C_1]_2 \lesssim\int_0^t \wt^{-1+\alpha/2}l^{-\alpha}D_1(l)\,d\tau \lesssim D_1(r)\,.
\end{equation*}
For the last bound take~$a=1+\eta$ or~$a=1/2+2\eta$ and substitute~$\tau=tx$. Then
\begin{equation*}
 \int_0^t\wt^{-1+\alpha/2}l^{a-\alpha}\,d\tau
 =r^a\int_0^1(1-x)^{-1+\alpha/2}x^{(a-\alpha)/2}\,dx\lesssim r^a
\end{equation*}
since~$\alpha>0$ and~$a-\alpha>-2$. As in the proof of~\eqref{eq:inner}, restricting first to~$\wt\ge\varepsilon$ and passing to the limit in~$L^2$ identifies the distributional derivative. Together these estimates give~\eqref{eq:nonV}.

\emph{The vertical velocity flux.}
For~$\Jo T_2$, the terms containing~$M$ have supremum and half-order seminorm bounded by~$C Nr^{3/2+\eta}$ in the weighted mode norms. For~$\Jo(u\otimes u)$ these two bounds are~$C N^2r^{1+2\eta}$ and~$C N^2r^{1/2+2\eta}$, respectively. Indeed, the first uses two~$L^2$ factors and the second uses one~$L^\infty$ and one~$L^2$ factor in~\eqref{eq:products}. Interpolation with parameter~$2\alpha$ gives
\begin{equation*}
 [\Jo(u\otimes u)]_{\dot C^\alpha}
 \lesssim N^2(r^{1+2\eta})^{1-2\alpha}(r^{1/2+2\eta})^{2\alpha}
 = N^2r^{1+2\eta-\alpha}\,.
\end{equation*}
Propagate the seminorm of the odd extension with~$m=2$,~$j=0$ in~\eqref{eq:heatint}. After multiplication by~$r^{\gamma\alpha}$ the net loss is~$r^{-c_0}$. Finally,
\begin{equation*}
 [C_2]_\infty\lesssim Nr^{1+\eta-\mu}+Nr^{1+\eta-\nu}+N^2r^{2\eta}\,.
\end{equation*}
Taking~$m=1$,~$j=0,\alpha$ gives~\eqref{eq:nonW}. For each bilinear term~$\mathcal P$ the preceding estimates retain the product of the two input norms. Writing
\begin{equation*}
 \mathcal P(f,g)-\mathcal P(\tilde f,\tilde g)
 =\mathcal P(f-\tilde f,g)+\mathcal P(\tilde f,g-\tilde g)
\end{equation*}
therefore gives the factor~$(N+\widetilde N)N_\Delta$ for the quadratic terms. The linear terms give~$N_\Delta$.
\end{proof}

\subsection{Solving the integral equations}\label{sub:fixed}

Fix~$B>0$. Using the mode from Proposition~\ref{prop:mode}, for~$|\rho|\le B$ we seek the solution in the form
\begin{equation}\label{eq:ansatz}
 w=\rho w_{\lin}+z_c\,,\qquad u=\cD_c w+p_c\,.
\end{equation}
Put~$\mathcal Z=X_d\times Y_d$ with the sum norm. We take~$b=(p_c,z_c)$ in the closed unit ball of~$\mathcal Z$ with~$z_c$ zero at both walls and both components satisfying the reality condition~$f_{-k}(t,z)=\av{f_k(t,z)}$. Define~$\Phi_\rho(p_c,z_c)=(p_c',z_c')$ by
\begin{equation}\label{eq:iteration}
 \begin{aligned}
 p_c'&=\mathcal F(u,w)\,,\\
 z_c'&=\cS\big((\cL\cD_c-Q\cK)w+\cL p_c'+\mathcal G(u,w)\big)\,.
 \end{aligned}
\end{equation}
We use the new first component in the second line. This allows the small bound on~$\mathcal F$ to pass through~$\cL$. All operators preserve reality. The second component vanishes at the walls by the Dirichlet heat flow, the definition of~$Q$ and Proposition~\ref{prop:inverse}. We verify absolute convergence for the individual fluxes in~\eqref{eq:mild} before any cancellations. At time~$\tau$, let~$a_p(f)=\sum_k\norm{f_k(\tau)}_{L^p(0,\pi)}$. With~$\eta=\sigma$ and~$N$ as in Lemma~\ref{lem:fluxes}, combining~\eqref{eq:one} and~\eqref{eq:hsum} with~$\sum_k m_\tau(k)^{-1}\lesssim l^{-2}$ gives
\begin{align*}
 a_2(v)&\lesssim l^{-1/2}+Nl^{-1/2+\eta}\,,\\
 a_\infty(v)+a_\infty(W)&\lesssim l^{-2/3}+Nl^{-1+\eta}\,,\\
 a_2(v\otimes v)+a_2(Wv)&\le (a_\infty(v)+a_\infty(W))a_2(v)
       \lesssim_N l^{-3/2+\eta}\,.
\end{align*}
At fixed~$t,k$ each integrand in~\eqref{eq:mild} thus has vertical~$L^2$ norm at most
\begin{equation*}
 C_{k,N}\big((1+\wt^{-1/2})l^{-3/2+\eta}+l^{-1/12}\big)\,.
\end{equation*}
The last term uses the exponent~$-1/12$ for~$DU$ and~$DL$ in the two tables in the proof of Lemma~\ref{lem:fluxes}. For the most singular term, the substitution~$\tau=tx$ gives
\begin{equation*}
 \int_0^t \wt^{-1/2}l^{-3/2+\eta}\,d\tau
 =t^{-1/4+\eta/2}\int_0^1(1-x)^{-1/2}x^{-3/4+\eta/2}\,dx<\infty\,.
\end{equation*}
This absolute convergence in~$L^2(0,\pi)$ suffices to pass~$J$ through the integrals and sum the Fourier products in~\eqref{eq:automatic} and~\eqref{eq:reconstruction}.

For fixed inputs~$(u,w)$ impose the same cutoff~$\wt\ge\eps>0$ in all heat integrals on the right of~\eqref{eq:mild}. At a fixed mode the heat operators and their first vertical derivatives then map~$L^2$ boundedly into~$H^1$, with bounds depending on~$\eps$. The preceding majorants allow us to sum the Fourier products at this cutoff. The outputs are Borel measurable in time, by approximation with finite sums and integration of the Borel integrands in~$H^1$.

Combine the background fluxes at the common cutoff as in the proof of Lemma~\ref{lem:fluxes}. The first background integral now has source~$f_0$ and requires only one vertical heat derivative. For~$T_1$ use~\eqref{eq:heatint} with~$m=1$ and~$j=0,1$. For~$wA$ and~$C_1$ the bounds on the second derivative follow from~\eqref{eq:carrier} and~\eqref{eq:translate}, respectively. Each bound is integrable up to~$\tau=t$, so the first output converges in~$H^1$ at every~$(t,k)$ as~$\eps\downarrow0$. For the second output the estimates on~$g_0$,~$\cL u$,~$\Jo T_2$ and~$C_2$ give convergence in~$C([0,\pi])$ by~\eqref{eq:two} and~\eqref{eq:heatint} at fixed~$k$. The limits are Borel measurable in the respective spaces. The same reasoning applies to~$\cL p_c'$ in~\eqref{eq:iteration} by the proof of~\eqref{eq:Lbound} with~$\zeta=d$. The scalar integrals for~$\cK$ are jointly Borel in time and height, and~\eqref{eq:powers} gives operator norm convergence of the series for~$\cS$ on~$Y_d$.

By~\eqref{eq:mode} and~\eqref{eq:inner} the inputs in~\eqref{eq:ansatz} are bounded in~$X_\sigma\times Y_\sigma$ by~$C(1+B)$. Their difference for two parameters and two points~$b,\tilde b$ of the ball is bounded by~$C(|\rho-\rho'|+\norm{b-\tilde b}_{\mathcal Z})$. Let
\begin{equation*}
 \eps_0=\min\{1/12-d,\ \sigma+c_0-d,\ 2\sigma-c_0-d,\ \sigma+1/3-c_0-d\} =47\sigma/300>0\,.
\end{equation*}
Lemmas~\ref{lem:heat} and~\ref{lem:fluxes} and Proposition~\ref{prop:inverse} give
\begin{align*}
 \norm{\Phi_\rho(b)}_{\mathcal Z}&\le C_B R_0^{\eps_0}\,,\\
 \norm{\Phi_\rho(b)-\Phi_{\rho'}(\tilde b)}_{\mathcal Z}
 &\le C_B R_0^{\eps_0}\big(|\rho-\rho'|+\norm{b-\tilde b}_{\mathcal Z}\big)\,.
\end{align*}
Indeed, the first power in the minimum comes from~\eqref{eq:zero}, the second from~\eqref{eq:outer}, and the last two from~\eqref{eq:nonV} and~\eqref{eq:nonW}. For~$\cL p_c'$ we use~\eqref{eq:Lbound} with~$\zeta=d$. In each passage to the faster space we used~$r^a\le R_0^a$ for~$a>0$.

Take~$R_0$ so small that~$C_B R_0^{\eps_0}\le1/2$. The contraction theorem gives fixed points~$b_\rho=(p_c^\rho,z_c^\rho)$ satisfying
\begin{equation}\label{eq:lipschitz}
 \norm{b_\rho-b_{\rho'}}_{\mathcal Z}\lesssim_B|\rho-\rho'|\,.
\end{equation}
Apply~$I-Q\cK$ to the second line of~\eqref{eq:iteration} at a fixed point, using~\eqref{eq:mode} and~\eqref{eq:ansatz}. The terms~$Q\cK w$ cancel, leaving~$w=\cL u+\mathcal G(u,w)$. The first equation gives~$u=\cD_c w+\mathcal F(u,w)$. Thus by~\eqref{eq:remainder},~\eqref{eq:mild} holds and~\eqref{eq:reconstruction} follows for every~$\rho$. Write~$u^\rho,w^\rho$ for the fields in~\eqref{eq:ansatz} associated with~$b_\rho$. Then~$v^\rho=U+u^\rho$ and~$W[v^\rho]=L+w^\rho$.

\subsection{The initial trace and the energy equality}\label{sub:trace}

We verify the solution properties before estimating the distance between two solutions. Fix~$\kappa$ as in Sect.~\ref{sec:transfer} and hence~$\sigma$ independently of~$\eps$ and~$B$. Given~$\eps>0$, choose~$\toplayer$ small enough for Proposition~\ref{prop:inverse} and the smallness condition in Theorem~\ref{th:main}, using Lemma~\ref{lem:data}. This fixes~$v_0$ independently of~$B$. Let~$T=R_0^2$ be as in the preceding construction and for the moment omit~$\rho$.

Fix~$0<s<T$. By~\eqref{eq:spaces}, uniformly on~$[s,T]$,
\begin{equation*}
 \sum_k(1+|k|^2)\norm{u_k(t)}_{H^1(0,\pi)}
 \lesssim_B\sum_k\frac{1+|k|^2}{(1+\sqrt s\,|k|)^8}<\infty\,.
\end{equation*}
The background is smooth on this interval. By one-dimensional Sobolev embedding,~$v$ and~$\nabla_H v$ are uniformly bounded. From~\eqref{eq:reconstruction},~$W=-\dv Jv$ is bounded, vanishes at both walls and satisfies~$\partial_z W=-\dv v$. Thus~$Wv$ has zero trace and, in spatial norms on~$\Omega_+$,
\begin{align*}
 \norm{\partial_z(Wv)}_2
 &\le\norm{\dv v}_2\norm v_\infty+\norm W_\infty\norm{\partial_z v}_2\,,\\
 \norm{\PP\dv(v\otimes v)}_2&\lesssim\norm v_\infty\norm{\nabla_H v}_2\,.
\end{align*}
Both right sides are bounded on~$[s,T]$. For~$s<t\le T$, the semigroup identity
\begin{equation*}
 S_N(t-s)\partial_z S_D(s-\tau)=\partial_z S_D(t-\tau)\qquad(0<\tau<s)
\end{equation*}
follows from the sine and cosine series. At each mode combine the integrals up to~$s$ in~\eqref{eq:mild} into the value at~$s$. For~$s<\tau<t$ the zero trace of~$Wv$ gives
\begin{equation*}
 \partial_z D_{t-\tau}(Wv)=N_{t-\tau}\partial_z(Wv)
\end{equation*}
by integration by parts in the cosine coefficients of~$\partial_z(Wv)$. Adding the heat formula for~$U$ on~$[s,t]$ gives
\begin{equation}\label{eq:restart}
 v(t)=S_N(t-s)v(s) -\int_s^t S_N(t-\tau)\big\{\PP\dv(v\otimes v)+\partial_z(Wv)\big\}(\tau)\,d\tau\,.
\end{equation}
Thus no initial trace of~$W$ is required.

The source in~\eqref{eq:restart} is bounded in~$L^2$ on~$[s,T]$ and~$v(s)\in H^1$. The Neumann eigenfunction expansion gives
\begin{equation*}
 v\in C([s,T];H^1)\cap H^1(s,T;L^2)\cap L^2(s,T;H^2)
\end{equation*}
with the homogeneous Neumann boundary condition. Indeed, for a Neumann eigenmode of~$-\Delta$ with eigenvalue~$\lambda_0$, let~$a$ and~$f$ be the coefficients of~$v$ and its heat source. Taking the squared modulus in~$a'+\lambda_0 a=f$ and using~$2\operatorname{Re}(a'\bar a)=(|a|^2)'$ gives
\begin{equation*}
 \lambda_0|a(t)|^2+\int_s^t(|a'|^2+\lambda_0^2|a|^2)\,d\tau =\lambda_0|a(s)|^2+\int_s^t |f|^2\,d\tau\,.
\end{equation*}
The right sides at~$t=T$ are summable by Parseval's identity. Since~$\lambda_0\ge1$ on the positive modes, the sum of~$(1+\lambda_0)|a(t)|^2$ over any tail of those modes is bounded uniformly on~$[s,T]$ by twice the corresponding tail on the right at~$T$. For~$\lambda_0=0$ we have~$a(t)=a(s)+\int_s^t f(\tau)\,d\tau$. This proves continuity in~$H^1$ for the representative in~\eqref{eq:restart}, including the prescribed endpoint~$T$. The two integrated squares give the stated time and space derivatives. By~\eqref{eq:flux} and~\eqref{eq:reconstruction} we have~\eqref{eq:pe} with~$\nabla_H p=-G\dv\av{v\otimes v}$. Testing by~$v$ gives the energy equality on~$[s,T]$. Indeed, the transport term is the integral of the divergence of~$(v,W)|v|^2/2$, whose boundary flux is zero. The pressure pairs to zero by the column constraint.

At time zero use~\eqref{eq:spaces} and~\eqref{eq:ansatz}. Parseval's identity and~$\sum_k(1+r|k|)^{-14}\lesssim r^{-2}$ give the first estimate below. Absolute summation gives the second, using the interpolation bound for~$[u]_\infty$,
\begin{equation}\label{eq:trace}
 \norm{u(t)}_2+r\norm{\nabla u(t)}_2\lesssim_B r^{1/2+\sigma}\,,\qquad \norm{u(t)}_\infty+\norm{w(t)}_\infty\lesssim_B r^{-1+\sigma}\,.
\end{equation}
Consequently~$\norm{u(t)}_3^3\le\norm{u(t)}_\infty\norm{u(t)}_2^2\lesssim_B r^{3\sigma}$. Also~$\norm{\nabla u(t)}_2^2\lesssim_B r^{-1+2\sigma}$ by~\eqref{eq:trace}, which is integrable since~$dt=2r\,dr$. These bounds for~$u$ and Lemma~\ref{lem:data} for~$U$ give strong continuity of~$v$ at zero in~$L^2\cap L^3$ and finite dissipation. Also~$\norm{U(t)}_\infty+\norm{L(t)}_\infty\lesssim r^{-2/3}$ by~\eqref{eq:one} and~\eqref{eq:hsum}. Since~$\sigma>0$, both velocities are in~$L^2(0,T;L^\infty)$. Passing to~$s=0$ in the energy equality is now justified.

Extend the fields to~$\Omega$ as in Sect.~\ref{sec:intro}. The boundary conditions exclude interface terms, and both sides of the energy equality double. Test~\eqref{eq:pe} on~$[s,T]$ with any field of the class in Definition~\ref{def:weak}, retaining the terminal term at~$T$. The pressure pairs to zero. Since~$\norm{W(t)}_2\lesssim\norm{\nabla_H v(t)}_2$, the two convection terms are integrable in space and time. We can let~$s\downarrow0$ using the strong trace.

To continue the solution from~$T$ we first change the spatial period. For an initial time~$t_0$ and~$a_*=2\pi$ the change to unit horizontal period is
\begin{equation*}
 (v',W',p')(x',t')=(a_*v,a_*W,a_*^2p)(a_*x',t_0+a_*^2t')\,.
\end{equation*}
All three space coordinates are rescaled. Each term in the momentum equation acquires the factor~$a_*^3$ and both energy and integrated dissipation acquire~$a_*^{-1}$. The half-height becomes~$1/2$ and the viscosities remain one. Take~$t_0=T$ and rescale the compatible~$H^1$ value at~$T$. By the three-dimensional Sobolev embedding it belongs to~$L^6$ with vertical derivative in~$L^2$. The existence result of Li and Titi~\cite{LT} therefore applies with the bounded summand equal to zero. Their energy identity holds for this continuation from its own initial time. Undo the scaling and join the continuation to our solution at~$T$. The endpoint terms in the weak formulations cancel and the energy equalities add, giving~\eqref{eq:weak} and~\eqref{eq:energy} globally. Weak continuity holds across~$T$, so Definition~\ref{def:weak} is satisfied. Applying the positive-time regularity result of Li and Titi~\cite{LT} to the joined solution rescaled with~$t_0=0$ gives smoothness at all positive times, including~$T$. This completes the verification of~\eqref{eq:regular}.

\subsection{Separation of the horizontal velocities}

\begin{proof}[Proof of Theorem~\ref{th:main}]
In Sect.~\ref{sub:fixed} we constructed the family. In Sect.~\ref{sub:trace} we verified the weak formulation, the regularity in~\eqref{eq:regular} and the energy equality~\eqref{eq:energy}. It remains to prove~\eqref{eq:separation}. Estimate~\eqref{eq:sample} distinguishes the vertical velocities along a sequence of times. To bound the~$L^2$ distance between the horizontal velocities from below at every sufficiently small positive time, we use a fixed ball of rescaled frequencies.

For~$\rho\ne\rho'$ set
\begin{equation*}
 D_v=\frac{v^\rho-v^{\rho'}}{\rho-\rho'}\,,\qquad Z=\frac{W[v^\rho]-W[v^{\rho'}]}{\rho-\rho'}\,.
\end{equation*}
These are also the normalized differences of~$u$ and~$w$. For any parameter-dependent quantity write~$\delta f=(f^\rho-f^{\rho'})/(\rho-\rho')$ and in particular~$\delta b=(b_\rho-b_{\rho'})/(\rho-\rho')$. With~$\chi_B=C_B R_0^{\eps_0}\le1/2$ as in Sect.~\ref{sub:fixed}, the difference estimate for the fixed points gives
\begin{equation*}
 \norm{\delta b}_{\mathcal Z}\le \chi_B(1+\norm{\delta b}_{\mathcal Z})\,,\qquad
 \norm{\delta b}_{\mathcal Z}\le\frac{\chi_B}{1-\chi_B}\,.
\end{equation*}
Thus~\eqref{eq:lipschitz} holds uniformly as~$\rho'$ tends to~$\rho$. Since~$w_e=Qw^*$, formula~\eqref{eq:ansatz} gives
\begin{align*}
 Z-w_e&=(w_{\lin}-w_e)+\delta z_c\,,\\
 D_v-\cD_c w_e&=\cD_c(Z-w_e)+\delta p_c\,.
\end{align*}
By~\eqref{eq:corrected} and Proposition~\ref{prop:mode},~$w_{\lin}-w_e$ is bounded in~$Y_d$. The bound on~$\delta b$ therefore controls the first right side in~$Y_d$ uniformly in both parameters. The second is then bounded in~$X_d$ by~\eqref{eq:inner}. Using~$Y_d\subset Y_\sigma$,~$X_d\subset X_\sigma$ and~$w_e\in Y_\sigma$, we obtain
\begin{equation}\label{eq:delta}
 \norm{Z-w_e}_{Y_d}+\norm{D_v-\cD_c w_e}_{X_d} +\norm Z_{Y_\sigma}+\norm{D_v}_{X_\sigma}\lesssim_B 1\,.
\end{equation}
In particular,~\eqref{eq:inner} with~$\eta=\sigma$ yields
\begin{equation*}
 [D_v-\cD_0 w_e]_2(t)
 \le [D_v-\cD_c w_e]_2(t)+[(\cD_c-\cD_0)w_e]_2(t)
 \lesssim_B r^{3/2+d}+r^{3/2+\sigma+c_0}\,.
\end{equation*}
Combining this with the argument for~\eqref{eq:trace} gives
\begin{equation}\label{eq:diff}
 \norm{D_v(t)}_2+r\norm{\nabla D_v(t)}_2\lesssim_B r^{1/2+\sigma}\,,\qquad [D_v-\cD_0 w_e]_2(t)\lesssim_B r^{3/2+d}\,,
\end{equation}
where we used~$\sigma+c_0>d$.

At time~$h^2s$, on~$I_h$ only the layer~$h$ occurs in~$\cD_0 w_e$. For~$\epsilon=\pm1$ put
\begin{equation}\label{eq:response}
 F_\epsilon(s,q,\theta)=-\ii\epsilon\kappa\sqrt K\,\ee^{-\kappa^2s}\int_0^s E_q(s-x)\big[H_\theta(x,q)-\ii\epsilon\ee^{-x}H_\theta(x,q-\epsilon e_2)\big]\,dx\,.
\end{equation}
Uniformly on compact subsets of~$(0,\infty)\times\R^2$ in~$(s,q)$, for~$q=hS_j k$ and~$z\in I_h$ we have
\begin{equation}\label{eq:asymp}
 (\cD_0 w_e)_k(h^2s,z) =h^{3/2+\sigma}a_h(z)e_h\left\{ \sum_{\epsilon=\pm1}\ee^{\ii\epsilon\kappa z/h}F_\epsilon(s,q,\theta_h(z)) +O(h^{\beta_2}+h^\gamma)\right\}\,.
\end{equation}
Indeed, the input mode~$k'=S_j(q-p)/h$ in~\eqref{eq:D0} belongs to~$\Z^2$, and
\begin{equation*}
 h^{-1-\sigma}(w_e)_{k'}(h^2x,z) =H_{\theta_h(z)}(x,q-p)-\frac z\pi h^{-1-\sigma}w^*_{k'}(h^2x,\pi)\,.
\end{equation*}
The last term is~$O(h^\gamma)$ for bounded~$x$ by the~$Y_\sigma$ bound on~$w^*$. Replacing~$p$ by~$\epsilon m e_2$ in~$\ee^{-|p|^2x}H_\theta(x,q-p)$ costs~$O(h^{\beta_2})$ by~\eqref{eq:profile}, uniformly in~$\theta$. Taking the probability average, summing over~$m$ and combining the two vertical heat factors gives~\eqref{eq:asymp}. The factor~$a_h$ is retained throughout, including at its zeros.

By~\eqref{eq:kernel} the operator~$\cA$ has zero output on~$q_1=0$, so~$H_\theta=H$ on this line. At~$q=0$ the eigenvalue equation gives~$H(x,0)=(\kappa/\lambda)^n H(x/\kappa^{2n},0)$ for every~$n$. Boundedness gives~$H(x,0)=0$. Hence~\eqref{eq:response} gives
\begin{equation*}
 F_+(s,0,\theta)=-\kappa\sqrt K\,\ee^{-\kappa^2s} \int_0^s\ee^{-x}H(x,-e_2)\,dx\,.
\end{equation*}
The real part of the integral tends to~$1/2$ by symmetry and~$\ell(H)=1$. Choose~$s_1>0$ so that it is at least~$1/4$ for~$s\ge s_1$. On~$\mathcal I=[s_1,s_1/\kappa^2]$ we obtain~$|F_+(s,0,\theta)|\ge\kappa\sqrt K\,\ee^{-s_1}/4$. The map~$\theta\mapsto H_\theta$ is continuous in~$\bB^1$, so~$F_+$ is jointly continuous. We can therefore choose an open ball~$B_q$ near zero, with~$0\notin\overline{B_q}$, on which the uniform lower bound persists. More precisely,
\begin{equation}\label{eq:ball}
 |F_+(s,q,\theta)|\ge c>0\qquad ((s,q,\theta)\in\mathcal I\times\overline{B_q}\times[0,1])\,.
\end{equation}

Divide the leading term in~\eqref{eq:asymp} by~$h^{3/2+\sigma}$ and take its squared~$L^2(I_h)$ norm. The two diagonal terms sum to
\begin{equation*}
 \int_0^1\big(|F_+(s,q,\theta)|^2+|F_-(s,q,\theta)|^2\big)\,d\theta\ge c^2
\end{equation*}
by~$d\theta_h=a_h^2\,dz$ and~\eqref{eq:ball}. For the cross term set~$y=z/\delta_h$ and~$\theta(y)=\int_0^y a^2$. The cross term is twice the real part of
\begin{equation*}
 \int_1^2\ee^{2\ii\kappa\delta_h y/h}a(y)^2 F_+(s,q,\theta(y))\av{F_-(s,q,\theta(y))}\,dy\,.
\end{equation*}
The amplitudes form a compact set in~$L^1(1,2)$, by continuity on the compact parameter set. Apply the Riemann--Lebesgue lemma on a finite~$\eps$-net and bound the remaining integrals by~$\eps$. Since~$\delta_h/h\to\infty$, the cross term tends uniformly to zero.

By~$\norm{a_h}_2=1$ and~\eqref{eq:diff}, the two errors after normalization cost~$O(h^{\beta_2}+h^\gamma)$ and~$O_B(h^{d-\sigma})$ in~$L^2(I_h)$. Thus there is~$j_1$ such that for~$j\ge j_1$,~$s\in\mathcal I$ and~$h S_j k\in B_q$,
\begin{equation*}
 \norm{(D_v)_k(h^2s)}_{L^2(I_h)}\ge c_1 h^{3/2+\sigma}\,.
\end{equation*}
We take~$j_1$ large enough that~$h_{j_1}^2\max\mathcal I\le T$. The ball contains a fixed square and~$S_j$ permutes the lattice. There are at least~$c_2h^{-2}$ such modes, with~$|k|\gtrsim h^{-1}$. Parseval's identity on~$\Omega_+$ gives
\begin{equation*}
 \norm{D_v(h^2s)}_2^2\gtrsim h^{1+2\sigma}\,,\qquad \norm{\nabla_H D_v(h^2s)}_2^2\gtrsim h^{-1+2\sigma}\,.
\end{equation*}
Since~$h_{j+1}^2\max\mathcal I=h_j^2\min\mathcal I$, the intervals~$h_j^2\mathcal I$ cover~$(0,T_*]$ for~$T_*=h_{j_1}^2\max\mathcal I$. On each such interval~$r\asymp h_j$. Together with~\eqref{eq:diff} and even reflection this proves~\eqref{eq:separation}.
\end{proof}

\subsection{The energy of the difference}\label{sub:work}

We identify the term that accounts for the separation in~\eqref{eq:separation}. Retain~$D_v,Z$ from the proof and put~$V=v^{\rho'}$. In the difference equation, transport of~$D_v$ by~$(v^\rho,W[v^\rho])$ pairs to zero with~$D_v$. Using~$\partial_z M=0$ we obtain, with the inner product on~$\Omega_+$,
\begin{equation*}
 \frac12\frac{d}{dt}\norm{D_v}_2^2+\norm{\nabla D_v}_2^2 =-\langle Z\partial_z A,D_v\rangle -\langle (D_v\cdot\nabla_H)V+Z\partial_z u^{\rho'},D_v\rangle\,.
\end{equation*}
We use~$L^p_z L^q_H=L^p((0,\pi);L^q(\T^2))$, with the outer variable always listed first. Estimate~\eqref{eq:delta} and Parseval's identity give the first bound below. The other two follow by summing the differentiated layer bounds in~\eqref{eq:one} using~\eqref{eq:hsum}.
\begin{equation*}
 \norm Z_{L^\infty_z L^2_H}\lesssim_B r^\sigma\,,\qquad \norm{\partial_z A}_{L^2_z L^\infty_H}\lesssim r^{-3/2}\,,\qquad \norm{\nabla_H U}_\infty\lesssim r^{-5/3}\,.
\end{equation*}
Thus the first pairing is bounded by~$C_B r^{-1+2\sigma}$ by~\eqref{eq:diff}. For the second pairing use~\eqref{eq:trace} and its analogue for~$D_v,Z$ from~\eqref{eq:delta}. Its modulus is at most
\begin{equation*}
 C_B\big(r^{-5/3}r^{1+2\sigma}+r^{-1+\sigma}r^{-1/2+\sigma}r^{1/2+\sigma}\big) \lesssim_B r^{-1+3\sigma}\,.
\end{equation*}
Both bounds are integrable in time. Since~$D_v$ has zero initial trace, integration and~\eqref{eq:separation} give
\begin{equation}\label{eq:work}
 -\int_0^t\langle Z\partial_z A,D_v\rangle\,d\tau =\frac12\norm{D_v(t)}_2^2+\int_0^t\norm{\nabla D_v}_2^2\,d\tau +O_B(r^{1+3\sigma})\asymp r^{1+2\sigma}
\end{equation}
for all sufficiently small~$t$. In particular, the work of the vertical velocity difference against the background shear has a definite sign after time integration.

\appendix
\section{Comparison with earlier uniqueness results}\label{sec:criteria}

A single family of vertical tests detects both the roughness of~$v_0$ and the growth of vertical Sobolev norms as~$t\downarrow0$. Put~$\omega=\kappa/h$ and
\begin{equation*}
 \phi_h=\omega^{-1}\partial_z\big(a_h\sin(\omega z)\big)\,.
\end{equation*}
This test has zero mean. It satisfies~$\norm{\phi_h}_2\lesssim1$,~$\norm{J\phi_h}_2\lesssim h$. Indeed,
\begin{equation*}
 J\phi_h=\frac{a_h\sin(\omega z)}{\omega}\,,\qquad \phi_h=a_h\cos(\omega z)+\frac{a_h'\sin(\omega z)}{\omega}\,.
\end{equation*}
For the two pairings below, integration by parts gives
\begin{equation*}
 \frac{1}{2\omega}\int_0^\pi (a_h^2)'\sin(\omega z)\cos(\omega z)\,dz =-\frac12\int_0^\pi a_h^2\big(\cos^2(\omega z)-\sin^2(\omega z)\big)\,dz\,,
\end{equation*}
and the integral of~$(a_h^2\sin^2(\omega z))'$ over~$(0,\pi)$ vanishes. Hence
\begin{equation*}
 \int_0^\pi a_h\cos(\omega z)\phi_h\,dz=\frac12\,,\qquad \int_0^\pi a_h\sin(\omega z)\phi_h\,dz=0\,.
\end{equation*}
On the disk~$\operatorname{dist}_{\T^2}(x_H,0)\le c h$ and for~$0\le t\le2h^2$ we claim
\begin{equation}\label{eq:test}
 \int_0^\pi (U\cdot e_h)\phi_h\,dz\ge c_1 h^{-1/2}\,.
\end{equation}
Indeed, the projection term and all other layers have zero pairing. For~$\epsilon=1$ put
\begin{equation*}
 p_m=m e_2+\xi\,,\qquad \psi_m=S_jp_m\cdot x_H/h\,,\qquad \chi_m=\exp(-(\kappa^2+|p_m|^2)t/h^2)\,.
\end{equation*}
Pairing each wave in~\eqref{eq:layer} with its conjugate gives the left side of~\eqref{eq:test} in the form
\begin{equation*}
 \sqrt{K/h}\sum_\xi\mu_h(\xi)\big(\chi_0\cos\psi_0+\chi_1\sin\psi_1\big)\,.
\end{equation*}
Here~$\chi_0$ is bounded below by a positive constant and~$|\psi_m|\le 3c$ using a representative in the disk. Taking~$c$ sufficiently small proves~\eqref{eq:test}.

For comparison with the initial data in~\cite{GGHHK}, the formula for~$\phi_h$ gives~$\norm{\phi_h}_\infty\lesssim h^{-1/6}$. Evaluating~\eqref{eq:test} at~$t=0$ throughout the horizontal disk therefore gives
\begin{equation*}
 \norm{v_0}_{L^\infty_H L^1_z}\ge \frac{c_1h^{-1/2}}{\norm{\phi_h}_\infty}\gtrsim h^{-1/3}
\end{equation*}
for every layer, so this mixed norm is infinite.

The initial-data criterion of Li and Titi~\cite{LT} requires, in particular, a representation~$v_0=f+b$ with~$\partial_z f\in L^2$ and~$b\in L^\infty$. If such a representation existed, we could use the zero endpoint values of~$J\phi_h$ to write
\begin{equation*}
 \int_0^\pi (f\cdot e_h)\phi_h\,dz =-\int_0^\pi(\partial_z f\cdot e_h)J\phi_h\,dz\,.
\end{equation*}
By~\eqref{eq:test},~$\norm{J\phi_h}_2\lesssim h$ and~$\norm{\phi_h}_1\lesssim h^{1/6}$, we would obtain
\begin{equation*}
 c_1h^{-1/2}\le Ch\norm{\partial_z f(x_H,\cdot)}_2+Ch^{1/6}\norm b_\infty
\end{equation*}
for almost every horizontal point in that disk. Absorbing the last term, squaring and integrating over the disk yields~$\norm{\partial_z f}_2^2\gtrsim h^{-1}$, a contradiction. The solution decomposition used by Li and Titi~\cite{LT} would also imply this representation. Indeed, for some~$T_0>0$ this decomposition gives~$v=F+V_{\rm bd}$ with
\begin{equation*}
 \partial_z F\in L^\infty(0,T_0;L^2(\Omega))\,,\qquad V_{\rm bd}\in L^\infty(\Omega\times(0,T_0))\,.
\end{equation*}
Choose times~$t_n\downarrow0$ at which both bounds hold. Along a subsequence the bounded parts converge weakly-$*$ to~$b$ in~$L^\infty$ and the vertical derivatives of the other parts converge weakly to some~$g$ in~$L^2$. Since~$v(t_n)\to v_0$ in~$L^2$, distributional differentiation gives~$\partial_z(v_0-b)=g$.

Take~$2h^2\le T$ in the local construction. For~$h^2\le t\le2h^2$, the pairing of~$u$ with~$\phi_h$ is~$O_B(h^{-1/2+\sigma})$ uniformly in~$x_H$, by summing~$[u]_2/m_t(k)$ over~$k$. Thus for small~$h$ the bound in~\eqref{eq:test} holds with~$U$ replaced by~$v$ and a smaller constant on~$h^2\le t\le2h^2$. Extend~$\phi_h$ evenly to the circle. On this circle the homogeneous seminorms disregard the vertical mean. For~$s\in\R$ write
\begin{equation*}
 \widehat g_n=\frac1{2\pi}\int_{-\pi}^{\pi}g(z)\ee^{-\ii nz}\,dz\,,\qquad \norm g_{\dot H_z^s}^2=2\pi\sum_{n\ne0}|n|^{2s}|\widehat g_n|^2\,.
\end{equation*}
The reflected test has mean zero and its odd primitive has~$L^2$ norm~$O(h)$. Thus~$\norm{\phi_h}_{\dot H_z^{-1}}\lesssim h$. H\"older's inequality in the Fourier sum gives~$\norm{\phi_h}_{\dot H_z^{-\eta}}\le\norm{\phi_h}_2^{1-\eta}\norm{\phi_h}_{\dot H_z^{-1}}^\eta\lesssim h^\eta$ for~$0\le\eta\le1$. The pairing on the circle is twice the pairing on the half interval. Vertical duality at each horizontal point in the disk therefore gives
\begin{equation*}
 \norm{v(t)}_{L^\infty_H\dot H_z^\eta}\gtrsim h^{-1/2-\eta} \qquad(h^2\le t\le2h^2)\,.
\end{equation*}
For~$2\le m<\infty$ take~$\eta=2/m$. Then
\begin{equation*}
 \int_{h^2}^{2h^2}\norm{v(t)}_{L^\infty_H\dot H_z^{2/m}}^m\,dt\gtrsim_m h^2 h^{-m/2-2}=h^{-m/2}\,.
\end{equation*}
To compare the vertical Sobolev norm with the Besov norm used by Binz and Iida~\cite{BI}, choose a smooth function~$\varphi$ supported in~$1/2\le|\xi|\le2$ with~$\sum_{j\in\Z}\varphi(2^{-j}\xi)=1$ for~$\xi\ne0$. Write~$\Delta_j^z$ for the vertical multiplier~$\varphi(2^{-j}n)$. At most three multipliers meet any given nonzero~$n$, and~$|n|\asymp2^j$ there. By Cauchy--Schwarz and Parseval, for almost every~$x_H$,
\begin{align*}
 \norm{v(x_H,\cdot)}_{\dot H_z^\eta}^2
 &\lesssim\sum_j 2^{2j\eta}\norm{(\Delta_j^z v)(x_H,\cdot)}_{L^2_z}^2\\
 &\le\sum_j 2^{2j\eta}\norm{\Delta_j^z v}_{L_z^2L_H^\infty}^2
 =:\norm{v}_{\dot B^{\eta}_{2,2,z}L_H^\infty}^2\,.
\end{align*}
Here~$L_z^2$ is taken on~$\T$. Taking the horizontal essential supremum shows that the Besov norm controls the mixed Sobolev norm above. One hypothesis of the weak--strong uniqueness result of Binz and Iida is
\begin{equation*}
 v\in L^m(0,T;\dot B^{2/m}_{2,2,z}L^\infty_H)\qquad\text{for some }2\le m<\infty\,.
\end{equation*}
Since~$h^{-m/2}\to\infty$ as~$h\downarrow0$, this Besov bound fails on every initial time interval.

\section*{Acknowledgment}

The authors thank Professor Yucong Wang of Xiangtan University for helping them choose the research problem and for advising them on the use of AI tools.

\section*{Statements and declarations}

\noindent\textbf{Funding.} The National Natural Science Foundation of China supported Menglan Liao (Grant~No.~12401290) and supported Zhong Tan in part (Grant~No.~12231016). Menglan Liao also received support from the Natural Science Foundation of Jiangsu Province (Grant~No.~BK20230946).

\smallskip
\noindent\textbf{Author contributions.} Menglan Liao and Zhong Tan contributed equally to this work. The authors are listed in alphabetical order by surname.

\smallskip
\noindent\textbf{Competing interests.} The authors declare that they have no financial or non-financial interests relevant to this work.

\smallskip
\noindent\textbf{Data and code availability.} This study uses no empirical data. The proofs are analytical and require no software.

\smallskip
\noindent\textbf{Ethics approval and consent.} This theoretical study involved no human participants or animals. Ethics approval and informed consent do not apply.

\smallskip
\noindent\textbf{Disclosure on AI Use.} OpenAI Codex was used to explore the construction of the solutions, derive and check estimates, search the literature, prepare references, and draft and revise the manuscript. It also generated scripts to check exponents and compare the kernels before and after rescaling. The authors assume responsibility for all content.

\par\bigskip
{\small\raggedright
 \noindent\textsc{\firstauthor}\par
 \noindent School of Mathematics, Hohai University, Nanjing 210098, China\par
 \noindent Laboratory of Mathematical Modeling and Intelligent Computing for Water Systems,\par
 \noindent Hohai University, Nanjing 211100, China\par
 \medskip
 \noindent\textsc{\secondauthor}\par
 \noindent School of Mathematical Sciences, Xiamen University, Xiamen 361005, China\par
}

\end{document}